\documentclass[final,5p,times]{elsarticle}
\biboptions{sort&compress}

\usepackage[utf8]{inputenc}
\usepackage{textcomp}
\usepackage{amsmath}
\usepackage{amssymb}
\usepackage[version=4]{mhchem}
\usepackage{siunitx}
\usepackage{longtable,tabularx}
\usepackage{gensymb}
\usepackage{float}
\usepackage{makecell}
\usepackage{booktabs}
\usepackage{placeins}
\usepackage{xcolor}
\definecolor{headerblue}{RGB}{20, 50, 90}
\definecolor{accentblue}{RGB}{35, 85, 140}
 \usepackage{lineno}  
\usepackage[hyphens]{url}
\usepackage{hyperref}
\usepackage{microtype}
\usepackage{wasysym}
\usepackage{trimclip}
\makeatletter
\DeclareRobustCommand{\moon}{%
  \ifmmode
    \mathord{\mathpalette\trim@leftmoon\relax}%
  \else
    \trim@leftmoon\textstyle\relax
  \fi
}
\newcommand{\trim@leftmoon}[2]{%
  \clipbox{0pt 0pt {0.42\width} 0pt}{$\m@th#1\text{\normalfont\leftmoon}$}%
}
\makeatother

\journal{Acta Astronautica}

\begin{document}

\begin{frontmatter}

\title{Reachability Informed Solar Sailing in the Earth-Moon System}

\author[1]{Zachary K. Funke\corref{cor1}\fnref{fn1}}
\ead{zachary.funke@colorado.edu}

\author[1]{Marcus J. Holzinger\fnref{fn2}}

\cortext[cor1]{Corresponding author.}
\fntext[fn1]{PhD Candidate.}
\fntext[fn2]{Professor, Hatfield Endowed Professor for Space Policy and Law.}

\affiliation[1]{organization={Department of Aerospace Engineering Sciences, University of Colorado Boulder},
                addressline={3775 Discovery Drive},
                city={Boulder},
                postcode={80303},
                state={CO},
                country={United States}}

\begin{abstract}
The cislunar region is known to be efficiently navigable for low-thrust spacecraft, but the extent to which this generalizes to underactuated solar sail thrust is not yet well understood. We propose using reachable set contours to make comparisons between electric and solar sail propulsion, support sailcraft design trades, and identify transfer geometry. The simulated dynamics use an ephemeris Sun-Earth-Moon gravity field with attitude-constrained ideal and optical sail force models. Reachable set contours are recovered through pseudo-arclength continuation along closed extremal fibers; their enclosed areas are measured and visualized. The presented methodology explores instrumentation to extend the time horizon to the month-long synodic period, offering insights into both the global morphology of the reachable set and a variety of attainable motion archetypes contained within. The results suggest a compelling advantage for steeper admissible control angles that are often associated with smaller form-factor solar sails. 
\end{abstract}



\end{frontmatter}


\section{Introduction}

Solar sails use photon momentum transfer from incident sunlight to propel spacecraft without the need for propellant, making the technology a good candidate for long-duration space missions in the inner solar system. Although the instantaneous thrust level is smaller than conventional alternatives, the lifetime accumulation of velocity change due to controlled solar radiation pressure can be quite high in comparison. NASA's NEA Scout mission, which would have deployed a 10-meter sail from a 6U CubeSat form-factor, could have accumulated between about 4 and 8 kilometers per second of $\Delta v$ over a 5-year mission life. The primary limitation is that the spatial directions in which this thrust can be applied is significantly constrained by the relative Sun geometry and operational considerations. 

Various mission concepts have been proposed to leverage a solar sail's capacity for sustained thrust, e.g.  geomagnetic storm early warning \cite{heiligersSunjammerPreliminaryEndtoEnd2014, heiligersExploringHeliogyrosOrbital2017, nasaSpaceStormSolar}, near-Earth asteroid rendezvous \cite{lantoineTrajectoryManeuverDesign2024a, oguriSolarRadiationPressure2020, oguriSolarSailingPrimer2022}, and polar survey \cite{gamezlosadaNewSolarSailOrbits2021, probstSunSailingPolar2022}, but comparatively few studies have holistically examined a solar sail's potential for dynamic transport in the Earth-Moon system. Initial exploration of cislunar solar sail dynamics characterized parking orbits in the restricted three-body problem \cite{mcinnesSolarSailParking1994, mcinnesSolarSailingTechnology2004a}. Later, various Earth-Moon system dynamical structures -- such as equilibrium points, periodic orbits, and heteroclinic connections -- were extended with augmentation under solar sail dynamics with predefined steering laws \cite{heiligersExtensionEarthMoonLibration2016, heiligersHomoHeteroclinicConnections2018, heiligersHomoHeteroclinicConnections2019a}. Others have considered the application of solar sail propulsion to discover control profiles for unique families of displaced lunar orbits \cite{wawrzyniakInvestigatingDesignSpace2011, wawrzyniakDynamicsControlSolarSail2011} and sail-augmented halo \cite{chujoSynodicResonantHalo2022} and quasi-halo orbits \cite{chujoQuasiperiodicOrbitsSmall2024c}. These studies are representative of a body of literature that have identified the potential viability of solar sailing in the cislunar region, but also highlight the complex and time-varying nature of the requisite control driven by both the gravitational environment and the evolving Sun geometry. 

Control theory is concerned with characterizing the interaction between a natural dynamical system and external control inputs; together, they form a controlled dynamical system. Recently, foundational analysis on the certification of solar sail controllability limits has been achieved for planetocentric two-body and restricted three-body dynamics with the Sun as a fixed primary \cite{herasimenkaControllabilityPropertiesSolar2023}. The use of reachable sets to characterize solar sail capability is relatively sparse, but the availability of fast approximate methods have made it more tractable. For example, heliocentric reachable sets for fixed-attitude sails launched from varying initial impulses have been generated using differential algebra domain-splitting methods \cite{fuDiffractiveSailSingleImpulseReachable2026a}; on the other hand, non-trivial admissible control sets can be mapped to reachable sets using optimal control methods, e.g. as used by \cite{araiRobustInterplanetaryTrajectory2026a, araiNonConvexReachableSetBasedRobust2026} with the first-order indirect multi-stage formulation of \cite{patelRapidAutomaticReachability2023} to characterize missed thrust events for hybrid-sail propulsion in the heliocentric two-body problem. 

Multi-body solar sailing was a central theme of the 13th Global Trajectory Optimization Competition (GTOC), which took place in October 2025. The scenario challenged participating teams to design a solar sail trajectory in a fictional exoplanetary solar system that maximized various science objectives. The highest-scoring results leveraged many planetary gravity assists connected by the gradual accumulation of the sail's continuous and controllable acceleration \cite{yarndleyExoplanetaryTourDesign2026}. The European Space Agency's Advanced Concept Team placed second in this competition \cite{esasadvancedconceptsteamGTOC13SolarSailing2025}; they note that reachability approximations proved instrumental for the design of complex multiple-gravity-assist trajectories \cite{izzoMaximumInitialMass2026a}, and propose a scalar-field reachability oracle based on a conventional low-thrust vehicle's maximum initial mass and a solar sail variant based on lightness number \cite{acciariniReachabilityLowThrustTrajectories2026} formulated in the planetocentric two-body problem. In this patched-conic setting, solar sail reachable sets can identify which planetary gravity-assists are reachable in a given time horizon, thereby directly informing the trajectory design trade space. 

The Earth-Moon system is less suited to a patched-conic representation with its relatively high mass ratio; mission design relies on explicit three- or four-body representations of the gravitational dynamics \cite{rossDynamicalSystemsThreeBody2022a}. In this regime, reachable set techniques that rely heavily on convexity, linearity, and time-invariance are severely challenged. Still, reachable set analysis is attractive because it allows for the exhaustive consideration of the interaction between the full admissible range of solar sail control input (i.e., its permissible orientations relative to the Sun) and an underlying, arbitrary vector field. This formulation naturally encompasses, e.g., the combination of perfectly-timed sail maneuvers with optimal use of solar gravity, Oberth magnification, and optimal fly-by targeting, since each of these phenomena emerge from the underlying optimal-control topology of the system. Previous work by the authors attempted to circumvent the inherent challenges present in the Earth-Moon dynamics by using indirect optimal control within a subspace pseudo-arclength continuation (PALC) routine \cite{funkeReachableSetBoundary2026a}, but the formulation caused the reachable set boundary to be disjoint in the sign of the local wavefront velocity (i.e., membership within the maximum- versus the minimum-time solution set). The scalar-field approach of \cite{acciariniReachabilityLowThrustTrajectories2026, izzoMaximumInitialMass2026a} inspired us to realize that the boundary can be recovered as a single, continuous family by changing the gauge constraint in the residual function. While the gauge constraint they use is based on the costate associated with their maximum-initial-mass or maximum-sail-strength parameters, we found that a unit norm constraint on the initial costate performed better in our PALC routine while obviating the need to increase the state dimension. 

This study thus builds on the subspace boundary-tracing method of \cite{funkeReachableSetBoundary2026a} by removing affine singularities in the continuation domain, resulting in better-conditioned one-parameter families. It also extends the method from the low-thrust circular restricted three-body problem (CR3BP) to solar sail-augmented ephemeris four-body dynamics, highlighting its utility in arbitrary dynamics. We also use coding agents to build upon the basic PALC implementation of \cite{funkeReachableSetBoundary2026a} with expanded instrumentation and tooling aimed at increasing algorithmic robustness, and report the most significant gains realized by these techniques. This allowed a practical extension of the time horizon from around 8 days to 30 days, which is inclusive of the synodic period of the Earth-Moon system and the fast-period of the Sun's apparent motion and thus representative of the dynamical system's time constant. Over this time period, collisions with the lunar surface become reachable, so we add altitude constraint handling as an additional methodological upgrade to the continuation routine. We also present methods of combining and verifying closed continuation loops, which we refer to as \emph{isochrones}, and quickly assembling them into representations of the reachable set. We use this technique to visualize the growth of solar sail isochrones in the Earth-Moon plane over time from both $L_1$ and $L_2$ starting points, compare the reachability of present-day solar sail designs, visualize the impact of non-ideal reflection and cone angle constraints, and quantify the difference in planar reachability between a solar sail and a conventional solar electric propulsion (SEP) engine with similar characteristics. 

Section \ref{sec:prelim} covers the construction of the system dynamics and associated reference frames, and its subsection \ref{sec:optcon} revisits indirect optimal control theory as it applies to this problem. Section \ref{sec:method} details the implementation of the upgraded PALC routine, the verification process, distillation into the reachable set projection, and a description of the software and hardware implementation with benchmark measurements. Section \ref{section:Results} reports the results of the numerical experiments with accompanying discussion. 

\section{Preliminaries}\label{sec:prelim}

	\subsection{Dynamical Model}
	
	The methodology of this paper is independent of the choice of dynamical model, so long as it is $C^2$ differentiable. Since the solar sail thrust must account for the Sun's location, it is natural to use four-body Earth-Moon-Sun gravitation. However, there is no requirement to use a simplified motion model outside of modest computational efficiencies; therefore, we select an ephemeris motion model for these bodies specified by the SPICE kernel DE440, made freely available by the Jet Propulsion Laboratory Navigation and Ancillary Information Facility (JPL NAIF). 
	
		\subsubsection{Coordinate Systems and Transformations}
		Vectors are denoted in boldface, e.g. position $\mathbf{r}$ and velocity $\mathbf{v}$. When they are preceded by a superscript as in ${}^\mathcal{X}\mathbf{r}$, the notation refers to the components of that vector expressed in the coordinate system $\mathcal{X}$.
		Define the inertial-aligned coordinate system $\mathcal{I}: \{\hat{\mathbf{I}}, \hat{\mathbf{J}}, \hat{\mathbf{K}}\}$  centered on the Earth-Moon barycenter and aligned with the International Celestial Reference Frame (ICRF). Let the Earth, Moon, and Sun be located at some instant in time ($t$) by the position vectors $\mathbf{r}_\oplus$, $\mathbf{r}_{\moon}$, and $\mathbf{r}_\odot$ and possess velocity vectors $\mathbf{v}_\oplus$, $\mathbf{v}_{\moon}$, and $\mathbf{v}_\odot$, respectively. 
		%
		The Earth-Moon rotating coordinate system $\mathcal{R}: \{\hat{\mathbf{X}}, \hat{\mathbf{Y}}, \hat{\mathbf{Z}}\}$ is centered at the Earth-Moon barycenter with first axis aligned with $\mathbf{r}_{\moon}$, third axis aligned with $\mathbf{r}_{\moon} \times \mathbf{v}_{\moon}$, and second axis completing a right-handed triad. The direction cosine matrix (DCM) mapping vector components from $\mathcal{R}$ to $\mathcal{I}$ is given by:
		\begin{equation}\label{eqn:RI_C}
		\begin{split}
		\hat{\mathbf{X} } = \frac{\mathbf{r}_{\moon}}{\|\mathbf{r}_{\moon}\|}, \quad \hat{\mathbf{Z} } &= \frac{\mathbf{r}_{\moon} \times \mathbf{v}_{\moon}}{\|\mathbf{r}_{\moon} \times \mathbf{v}_{\moon}\|}, \quad \hat{\mathbf{Y} } =\hat{\mathbf{Z} } \times \hat{\mathbf{X} }  \\
		{}_\mathcal{R}^\mathcal{I}\mathbf{C} &= \left[ \hat{\mathbf{X}} ~~\big\vert~~\hat{\mathbf{Y} } ~~\big\vert~~ \hat{\mathbf{Z} } \right]
		\end{split}
		\end{equation}
		
		
		The Earth-Moon pulsating coordinate system $\mathcal{P}: \{\hat{\mathbf{x}}, \hat{\mathbf{y}}, \hat{\mathbf{z}}\}$ is co-aligned with $\mathcal{R}$ and scaled by the instantaneous Earth-Moon separation $r_{\oplus\rightarrow\moon}$. This specifies the primary reference frame used in this paper for both visualization and the enforcement of necessary optimality conditions, i.e. the definition of isochrone boundaries. The DCM mapping from $\mathcal{P}$ to $\mathcal{I}$ is:
		\begin{equation}\label{eqn:PR_C}
		{}_\mathcal{P}^\mathcal{I}\mathbf{C}=r_{\oplus\rightarrow\moon} {}_\mathcal{R}^\mathcal{I}\mathbf{C}
		\end{equation}
		The Sun-aligned Ecliptic Pole coordinate system $\mathcal{S}: \{\hat{\mathbf{R}}, \hat{\mathbf{T}}, \hat{\mathbf{N}}\}$ is centered on the spacecraft located by $\mathbf{r}$ and has first axis aligned with $\mathbf{r}-\mathbf{r}_\odot$, second axis aligned with $\hat{\mathbf{E}}\times \hat{\mathbf{R}}$ (where $\hat{\mathbf{E}}$ points to the north pole of the ecliptic offset from the terrestrial north pole by the obliquity angle $\epsilon\approx 23.43928\degree$), and third axis pointing into the ecliptic's northern hemisphere and completing a right-handed triad. This coordinate system is used to compute the components of the solar radiation pressure (SRP) force vector, and it defines the reference frame in which the solar sail control attitudes are defined. A spacecraft can measure its orientation in $\mathcal{S}$ using only star trackers and a sun sensor. The DCM mapping from $\mathcal{S}$ to $\mathcal{I}$ is:
		\begin{equation}
		\begin{split}
		{}_\mathcal{S}^\mathcal{I}\mathbf{C}(t) &= \left[\hat{\mathbf{R}} ~~\vdots~~ \hat{\mathbf{T}} ~~\vdots~~ \hat{\mathbf{R}}\times \hat{\mathbf{T}}\right], \quad \hat{\mathbf{R}}=\frac{\mathbf{r}(t)-\mathbf{r}_\odot(t)}{\|\mathbf{r}(t)-\mathbf{r}_\odot(t)\|}, \\
		\hat{\mathbf{T}} &= \frac{\hat{\mathbf{E}}\times \hat{\mathbf{R}}}{\|\hat{\mathbf{E}}\times \hat{\mathbf{R}}\|}, \quad \hat{\mathbf{E}}=\begin{bmatrix}0 \\ -\sin(\epsilon) \\ \cos(\epsilon) \end{bmatrix}, ~~ \epsilon=23.43928\degree
		\end{split}
		\end{equation}
The SRP acceleration is computed in $\mathcal{S}$ and rotated into $\mathcal{I}$ to combine with the gravitational force model computed in that frame. Since $\mathcal{P}$ is accelerating with respect to $\mathcal{I}$, it is necessary to use the transport theorem to properly account for the kinematic transformation. Unlike in simplified motion models, accelerations in the ephemeris model can possess higher-order terms (fictitious forces beyond Coriolis and centrifugal force, e.g. Euler force), so we adopt a chain-rule matrix form for compactness. Introduce the state vector ${}^{\mathcal{X}}\mathbf{x}=[{}^{\mathcal{X}}\mathbf{r}, {}^{\mathcal{X}}\mathbf{v}]^\top$, where the dummy variables $\mathcal{X}$ and $\mathcal{Y}$ denote any distinct coordinate systems:
		\begin{equation}\label{eqn:chain_rule}
		{}^{\mathcal{Y}}\mathbf{x} = {}_\mathcal{X}^\mathcal{Y}\mathbf{D}(t) {}^{\mathcal{X}}\mathbf{x}, \quad {}_\mathcal{X}^\mathcal{Y}\mathbf{D}(t)= \begin{bmatrix}
		{}_\mathcal{X}^\mathcal{Y}\mathbf{C}(t) & \mathbf{0} \\ {}_\mathcal{X}^\mathcal{Y}\dot{\mathbf{C}}(t) & {}_\mathcal{X}^\mathcal{Y}\mathbf{C}(t)
		\end{bmatrix}
		\end{equation}
		where the dot notation denotes the elementwise-scalar time derivative of the DCM, which is efficiently and exactly computed via automatic differentiation. 
		
		This paper makes extensive use of the indirect method (as will be explained in detail in Section \ref{section:Indirect}), which introduces the \emph{costate vector} $\mathbf{p}=[\mathbf{p}_\mathbf{r}, \mathbf{p}_\mathbf{v}]^\top$ to adjoin the state dynamics as is customary when applying Pontryagin's minimum principle. The state-costate equations of motion are also computed in $\mathcal{I}$, but must be rotated to $\mathcal{P}$ for evaluation of the constraint residual in the PALC routine. Unlike the kinematic state $\mathbf{x}$, the costate transforms covariantly, satisfying:
		\begin{equation}\label{eqn:covariant}
		{}^{\mathcal{Y}}\mathbf{p} = {}_\mathcal{X}^\mathcal{Y}\mathbf{D}^\dagger(t) {}^{\mathcal{X}}\mathbf{p}, \quad {}_\mathcal{X}^\mathcal{Y}\mathbf{D}^\dagger(t)= \begin{bmatrix}
		{}_\mathcal{X}^\mathcal{Y}\mathbf{C}(t) & \mathbf{0} \\ {}_\mathcal{X}^\mathcal{Y}\dot{\mathbf{C}}(t) & {}_\mathcal{X}^\mathcal{Y}\mathbf{C}(t)
		\end{bmatrix}^{-\top}
		\end{equation}
		
		Finally, we adopt a coordinate scaling to non-dimensional distance units (DU), time units (TU), and combinations thereof to improve numerical conditioning. The following quantities are used for normalization:
		\begin{itemize}
\item Characteristic length: $L^\star = 384,400~\text{km}$ (average Earth-Moon separation)
\item Characteristic gravitational parameter: $\mu^\star = \mu_\oplus + \mu_{\moon}$ (combined Earth-Moon mass parameter)
\item Characteristic time: $t^\star = \sqrt{(L^\star)^3/\mu^\star}$ (radian-period of Earth-Moon orbit)
\end{itemize}
		
		\subsubsection{Sun-Earth-Moon Ephemeris Model}
		
		The SPICE planetary ephemeris kernels encode the positions $\mathbf{r}(t)$ of solar system planets, moons, and barycenters as Chebyshev polynomial coefficients for a sequence of time segments. Chebyshev polynomials are defined recursively over a normalized time domain $\tau\in[-1,1]$:
		\begin{equation}\label{eqn:Chebyshev}
		\begin{split}
		\mathbf{r}(\tau) &= \sum_{k=0}^{N-1} \mathbf{c}_k T_k(\tau), \qquad T_0(\tau)=1, \qquad T_1(\tau)=\tau, \\
		T_k(\tau) &= 2\tau T_{k-1}(\tau)-T_{k-2}(\tau) \quad \text{for } k\geq 2
		\end{split}
		\end{equation}
		where the kernel file provides the three-element coefficients $\mathbf{c}_k$ and Chebyshev polynomials $T_k (\tau)=\cos(k\cos^{-1}\tau)$. Instead of retrieving the position by evaluating the sum head-on, we use a Clenshaw recurrence for speed and numerical stability. Introduce auxiliary variables $\mathbf{b}_k$ and loop backwards from $N$:
		\begin{align}\label{eqn:Clenshaw}
		\mathbf{b}_k &= \mathbf{c}_k + 2\tau \mathbf{b}_{k+1}-\mathbf{b}_{k+2}, \quad \mathbf{b}_N=\mathbf{0}, \quad \mathbf{b}_{N+1}=\mathbf{0} \\ 
		\mathbf{r}(\tau) &= \mathbf{c}_0 + \tau \mathbf{b}_1 -\mathbf{b}_2
		\end{align}
		An advantage of Clenshaw's recurrence is that the velocity can be simultaneously computed. Recognizing that $\text{d}(\mathbf{b}_k)/\text{d}\tau=\mathbf{b}_k^\prime=2\mathbf{b}_{k+1}+2\tau \mathbf{b}^\prime_{k+1}-\mathbf{b}^\prime_{k+2}$, the normalized-time velocity is given by the chain rule:
		\begin{equation}
		\mathbf{v}(\tau)=\mathbf{r}^\prime(\tau)=\mathbf{b}_1 +\tau \mathbf{b}^\prime_1 -\mathbf{b}^\prime_2
		\end{equation}
		
		In the inertial frame, the acceleration due to gravity experienced by a massless particle is given by the barycentric N-body problem. Here, we define the displacement from a gravitational body to the spacecraft $\mathbf{d}_\bullet \equiv \mathbf{r}-\mathbf{r}_\bullet$, drop the superscript $\mathcal{I}$ for clarity, and note that all vector quantities and their magnitudes are functions of time: 
		\begin{equation}
		\begin{split}
		\mathbf{a}_g(t) = -\sum_{\bullet\in\{\oplus,\moon\}} \mu_\bullet\frac{\mathbf{d}_\bullet}{d_\bullet^3} - \sum_{\circ\notin\{\oplus,\moon\}} \mu_\circ\left( \frac{\mathbf{d}_\circ}{d_\circ^3}+\frac{\mathbf{r}_\circ}{r_\circ^3} \right)
		\end{split}
		\end{equation}
		where the tidal influences of bodies other than the Earth and Moon (i.e., the Sun) are accounted for by subtracting their gravitation on the Earth-Moon barycenter at the origin of $\mathcal{I}$. 
		
		The ephemeris Sun-Earth-Moon system possesses equilibria (Lagrange points), but unlike in the circular restricted three-body problem (CR3BP), their positions are not fixed; the Sun's gravitation and motion relative to the $\mathcal{P}$ frame imbues the equilibria with an additional frequency. We refer to these equilibria as Lagrange point \emph{dynamical equivalents} (DE). Their instantaneous positions are the five roots of ${}^\mathcal{P}\mathbf{a}_g(t)$, the total acceleration in the $\mathcal{P}$ frame, which are in practice obtained numerically using \texttt{scipy.optimize.root()} with nearby initial guesses based on the corresponding locations of the CR3BP Lagrange points. This study investigates isochrones initialized from the $L_1$ and $L_2$ DEs. The electric propulsion scenario uses this ballistic (pure gravitational) equilibrium. 
		
		\subsubsection{Solar Sail Force Model}\label{section:sailForceModel}
		
		For the solar sail, define the normal vector to the reflective plane $\mathbf{n}$. Then, introduce two control variables: the pitch (solar incidence) angle $\alpha$ and the clock angle $\beta$. The sun-facing sail normal vector components in the $\mathcal{S}$ frame are given by:	
		\begin{equation}\label{eqn:sailNormal}
		{}^\mathcal{S}\mathbf{n}=\begin{bmatrix}-\cos\alpha \\ \sin\alpha \sin\beta  \\ \sin\alpha \cos\beta \end{bmatrix}
		\end{equation}
where $\alpha$ measures the angular distance between $\mathbf{n}$ and the sunward vector $-\hat{\mathbf{R}}$ while $\beta$ is the angle from $\hat{\mathbf{N}}$ to $\mathbf{n}$'s projection on the $\hat{\mathbf{T} } $-$\hat{\mathbf{N} } $ plane, measured clockwise about $\hat{\mathbf{R} } $. 

		The medium-fidelity \emph{thermo-optical monoplane} sail reflection model assumes that some fraction of sunlight is reflected specularly, some diffusely, and some is absorbed; furthermore, the sail emits blackbody radiation at its equilibrium temperature. Following \cite{mcinnesSolarSailingTechnology2004a}, use $\tilde{r}$ to denote the reflected fraction, $s$ to denote the specular subfraction, $\varepsilon_f$ and $\varepsilon_b$ as the front and back emissivities, and $B_f$ and $B_b$ as the non-Lambertian fractions of the front and back of the sail. Then, following \cite{lantoineTrajectoryManeuverDesign2024a}, consolidate these into two summary coefficients, the direct parameter $\psi_o$ and the indirect parameter $\nu_o$, as follows: 
		\begin{equation}\label{eqn:thermoOptical}
		\begin{split}
		\psi_o &= \frac{\tilde{r}s}{2}, \qquad \nu_o = \frac{B_f}{2}\left[(1-s)\tilde{r}+(1-\tilde{r})\bar{\varepsilon}\right], \\
		\bar{\varepsilon} &= \frac{\varepsilon_f - (B_b/B_f)\varepsilon_b}{\varepsilon_f + \varepsilon_b}
		\end{split}
		\end{equation}
		Then, the sail acceleration components in $\mathcal{S}$ are given by:
		\begin{equation}\label{eqn:sailForce}
		\begin{split}
		{}^\mathcal{S}\mathbf{a}_{\text{SRP}}(t) &= \kappa(t)\cos(\alpha)\begin{bmatrix}2\nu_o \cos(\alpha )+4\psi_o \cos^{2}(\alpha )+(1-2\psi_o ) \\ -(2\nu_o +4\psi_o \cos(\alpha ))\sin(\alpha )\sin(\beta ) \\ -(2\nu_o +4\psi_o \cos(\alpha ))\sin(\alpha )\cos(\beta ) \end{bmatrix}, \\
		\kappa(t) &= \frac{W_{\oplus}}{\text{c}\sigma } \left(\frac{1~\text{AU}}{\|\mathbf{r}(t)-\mathbf{r}_{\odot}(t)\|}\right)^{2}
		\end{split}
		\end{equation}
		where $W_\oplus$ is the solar irradiance at $1~\text{AU}$, $\sigma$ is the areal density in units of mass per area, and $\text{c}$ is the speed of light in vacuum. The characteristic acceleration, or peak acceleration at $1~\text{AU}$, is given by $2\kappa$.  A sail assumed to be ideally reflecting, $\psi_o=0.5$ and $\nu_o=0.0$, possesses the ideal acceleration envelope:
		\begin{equation}
		{}^\mathcal{S}\mathbf{a}_{\text{SRP, ideal}} = -2\kappa(t)\cos^2 (\alpha) {}^\mathcal{S}\mathbf{n}
		\end{equation}
		The sail cannot produce a thrust pointing into the hemisphere facing the Sun, although it can be directed in a mixture of transverse and radial directions away from it. The maximum acceleration is achieved at zero solar incidence, $\alpha=0$. 
		
		The combined inertial acceleration of the SRP-augmented sailcraft is then:
		\begin{equation}
		{}^\mathcal{I}\mathbf{a}_{\text{sail}}(t)={}^\mathcal{I}\mathbf{a}_g(t) + \eta {}_\mathcal{S}^\mathcal{I}\mathbf{C}(t) {}^\mathcal{S}\mathbf{a}_\text{SRP}(t,\alpha,\beta)
		\end{equation}
		where $\eta\in[0,1]$ modulates the strength of a virtual sail. Because the solar sails are modeled with operationally realistic maximum cone angles, which do not permit ballistic motion, ballistic equilibria are not attainable. Instead, we compute the instantaneous locations of the \emph{sail-augmented DEs} as the roots of the combined gravitational, SRP, and rotating-frame vector field for a face-on, $\eta$-modulated sail at rest in the $\mathcal{P}$ frame:
		\begin{equation}\label{eqn:gravSail}
		\mathbf{0}={}^\mathcal{P}\mathbf{a} = \left(\ddot{\mathbf{C}} - 2 \dot{\mathbf{C}}\mathbf{C}^{-1}\dot{\mathbf{C}}\right){}^\mathcal{I}\mathbf{r}  +  \mathbf{C}{}^\mathcal{I}\mathbf{a}_\text{sail}(\alpha=0, \beta=0)
		\end{equation}
		where automatic differentiation supplies the time derivatives of $\mathbf{C} = {}_\mathcal{I}^\mathcal{P}\mathbf{C}(t)$, and ${}^\mathcal{I}\mathbf{v}=-\mathbf{C}^{-1}\dot{\mathbf{C}}{}^\mathcal{I}\mathbf{r}$ follows from ${}^\mathcal{P}\mathbf{v}=\mathbf{0}$.
		
		
		If $\eta=1$, the sail can only exist momentarily in equilibrium using $\alpha=0$, and is only locally accessible in a half-space with zero Lebesgue measure. However, if $\eta < 1$, the requisite sail strength becomes smaller, shifting down the $\hat{\mathbf{R}}$ axis. While this control acceleration is not instantaneously accessible (it does not lie on the sail's actual admissible acceleration set $U_\text{sail}$, a 2-dimensional surface), it may be finite-time accessible e.g. via a rolling clock-angle program provided that $\eta$ is chosen to keep the control set point between the actual sail's peak radial acceleration at $\alpha=0$ and its minimum radial acceleration at $\alpha_\text{max}$. Put another way, leaving the control angle rates $\dot{\alpha}, \dot{\beta}$ unconstrained results in a relaxation of the zero-measure instantaneous control surface $\mathbf{a}_\text{SRP}(\alpha, \beta)$ into a convex volume with finite measure in $\mathbb{R}^3$, which simplifies the optimal control problem \cite{oguriLosslessControlConvexFormulation2024}. With this formulation, the reduced-strength ($\eta<1$) control set point lies in the interior of the admissible control set's convex relaxation, such that the sail's set point is comparable to the ballistic zero-thrust origin of the SEP model, albeit with directional anisotropy and time-varying orientation. Placement of the solar sail initial condition at this instantaneous equilibrium of the gravitational and control set-point accelerations allows control accessibility in every direction, a valid comparison to initializing the SEP scenario at the ballistic equilibrium point. 
		
		
		A \emph{sail steering law} refers to the schedule of control angles $\alpha, \beta$ that achieve a specific guidance objective. In this paper, we use the \emph{inner-product-maximizing} steering law with respect to the classical primer vector guidance prescription, following \cite{mcinnesSolarSailingTechnology2004a, oguriSolarSailingPrimer2022, funkeGradientBasedGuidance2026}. If the angle $\gamma$ measures the angular difference between the guidance prescription $\mathbf{k}$ (a 3-vector) and $\hat{\mathbf{R}}$, then under ideal reflection this steering law is analytic:
		\begin{equation}
		\begin{split}
		\alpha^\star &= \frac{1}{2}\left[\gamma -\sin^{-1}\left(\frac{\sin{\gamma}}{3}\right)\right], \\
		\alpha^* &= \text{median}(0, \alpha^\star, \alpha_{\text{max}}), \quad \beta^* = \texttt{arctan2}(-\mathbf{k}_{\hat{\mathbf{T}}}, -\mathbf{k}_{\hat{\mathbf{N}}})
		\end{split}
		\end{equation}
		Otherwise, if $\psi_o\neq0.5$ or $\nu_o\neq0.0$, the steering law has no closed form solution; it can be obtained via root-finding, but we adopt the method of \cite{oguriSolarSailingPrimer2022} which uses a first-order Taylor approximation. 
		
		This study selects three point designs for solar sails. The first two are derived from real missions: NEA Scout was a 6U CubeSat designed to image and rendezvous with near-Earth asteroids, here modeled with a heavier payload and reduced cone limit; and Solar Cruiser, a conceptual design for a $1653~\text{m}^2$ sail which may launch as the Space Storm Solar Sail Sentinel (S5) mission \cite{nasaSpaceStormSolar} as early as 2030 \cite{bonnerSoodAwardedThree2026}. Where realistic (optical) reflection is modeled, its parameters are $\psi_o=0.426465$ and $\nu_o=-0.014677$. The third is a lower-performance sail intended to give insight into higher areal density profiles. A critical design parameter is the maximum pitch angle allowed by operational constraints, which tends to be driven by momentum management margin for roll disturbance torque rejection \cite{tylerAttitudeControlApproach2023}, but could also be driven e.g. by solar array geometry and power constraints. These modeling parameters are summarized in the table below. 
		
		\begin{table*}[tbp]
  \centering
  \caption{Modeling parameters for simulated solar sails under ideal reflection}
  \label{tab:sailcraft_parameters}
  \vspace{0.6em}
  \begin{tabular}{l c c c }
    \toprule
    \textbf{Spacecraft} & \textbf{Characteristic Acceleration} & $\boldsymbol{\alpha_{\text{max}}}$ & \textbf{5-year $\Delta v$ Total (min, max)} \\
                        & $[\text{mm/s}^2]$                    & $[\text{deg}]$     & [km/s]                   \\
    \midrule
    Solar Cruiser          & $0.12$                              & $17$            & (17.32, 18.94)                  \\
    NEA Scout             & $0.05$                              & $45$             & (3.95, 7.89)                      \\
    ``Vanguard''           & $0.03$                              & $60$             & (1.18, 4.73)                       \\
   \bottomrule
  \end{tabular}
\end{table*}
		
		\subsubsection{Electric Propulsion Force Model}\label{section:sepForceModel}
		
		We compare solar sail propulsion to a constant-$I_{sp}$ engine for a continuous, low-thrust spacecraft. The engine possesses a peak thrust $T_{\text{max}}$ and a constant exit velocity $v_e = I_{sp}g_0$, where $g_0$ is the standard Earth gravity in $\text{DU}/\text{TU}^2$. The spacecraft has a wet (initial) mass of $m_0$. Following the observation of others \cite{taheriCostateInitializationMinimumtime2017, bowerfindRapidApproximationLowThrust2024}, the mass dynamics are decoupled from the state dynamics when thrust is guaranteed to be extremal (thrust level always at $T=T_{\text{max}}$) by the behavior of the switching function with free final mass. Since the remaining spacecraft mass at any given time is deterministic:
		\begin{equation}
		\dot{m}(t) = -T_{\text{max}}v_e^{-1} \implies m(t)=m_0 - \left(T_{\text{max}}v_e^{-1}\right)t
		\end{equation}
Then, the thrust-augmented acceleration is computed as:
		\begin{equation}
		{}^\mathcal{I}\mathbf{a}_{\text{EP}}={}^\mathcal{I}\mathbf{a}_g(t) + \frac{T_\text{max}}{m(t)}{}^\mathcal{I}\hat{\mathbf{u}}(t)
		\end{equation}
		where ${}^\mathcal{I}\hat{\mathbf{u}}(t)$ is the instantaneous thrust orientation unit vector in the inertial-aligned reference frame. 
		

		The simulation parameters for the electric propulsion are linked to the baseline minimum 5-year $\Delta v$ of NEA Scout, that is, $4.75~\text{km/s}$. Assume that a commercial off-the-shelf Hall Effect thruster is used with $I_{sp}=1500~\text{s}$ and $T_\text{max}=39~\text{mN}$. With a wet mass of $660.91~\text{kg}$, a fuel mass fraction of $27.59\%$ satisfies the lifetime $\Delta v$ requirement, leaving a dry mass of $478.58~\text{kg}$ for the combined bus and payload. This is comparable to the mass allocation of NASA's Double Asteroid Redirect Test (DART) spacecraft, which flew with a $638~\text{kg} $ wet mass and a $483~\text{kg} $ dry mass with a $20.14\%$ Xenon fuel mass fraction \cite{sarliNasaDoubleAsteroid2017a}. The assumed specific impulse is close to the DART NEXT-C gridded-ion thruster's $0.65~\text{kW}$ throttle point \cite{hermanNASAsEvolutionaryXenon2010}, with a somewhat higher thrust efficiency typical of Hall thrusters at that power. 
		
\begin{figure}[tbp]
    \centering
    \includegraphics[width=\columnwidth]{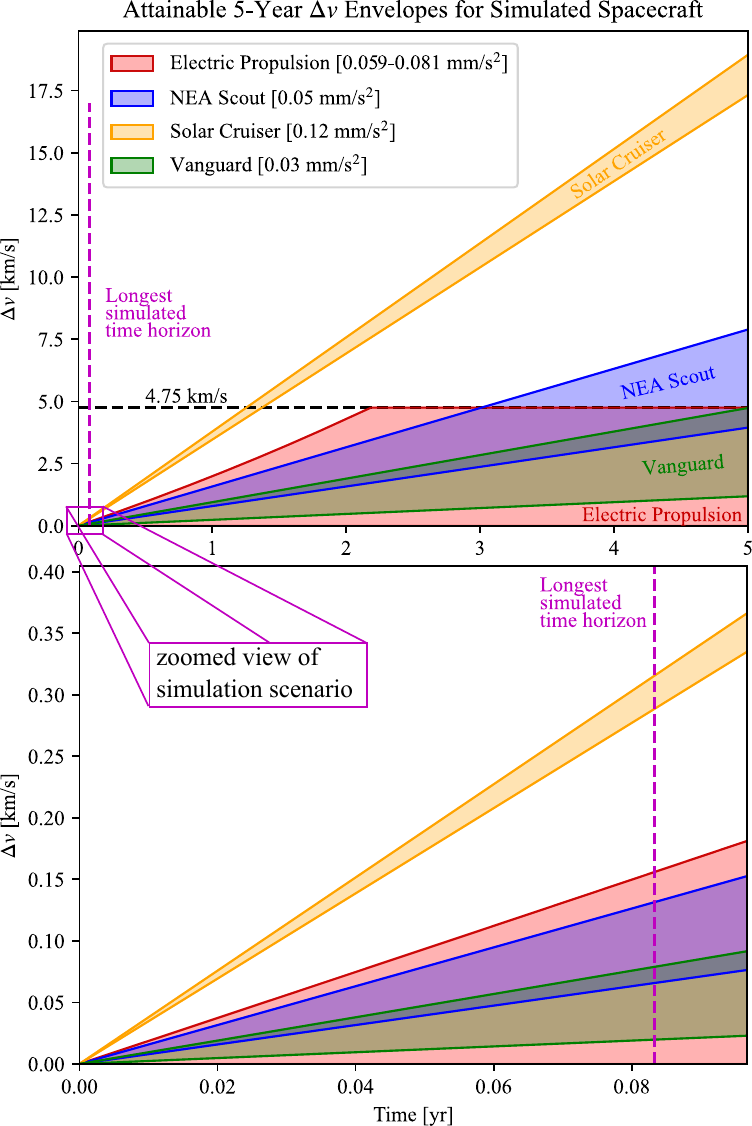}
    \caption{Comparison of lifetime $\Delta v$ envelopes between the solar sail designs in Table \ref{tab:sailcraft_parameters} and the electric propulsion spacecraft.}
    \label{fig:attainableDV}
\end{figure}
		
	\subsection{Reachable Sets in Optimal Control}\label{sec:optcon}
	
	Here we introduce the concept of the \emph{reachable set}. For our purposes, we consider reachable sets from a singleton initial state $\mathbf{x}_0$ for a fixed final time (time horizon) $t_f$. The reachable set $R\subset\mathbb{R}^6$ contains all admissible states at $t_f$ that a spacecraft can reach from $\mathbf{x}_0$ under the influence of bounded control. The reachable set is separated from unreachable state space by its codimension-1 boundary $\partial R$. States belonging to $\partial R$ can be found in a number of ways, one of which is by solving two-point boundary value problems (TPBVPs) associated with the indirect method of optimal control. For more comprehensive treatments of optimal control theory and its foundations in the calculus of variations, we direct the reader to excellent resources in the literature \cite{brysonAppliedOptimalControl1975, lawdenAnalyticalMethodsOptimization2006, longuskiOptimalControlAerospace2014}
		
		\subsubsection{Indirect Method Formulation}\label{section:Indirect}
		Indirect optimal control is classically framed as the minimization of a cost functional $J$:
		\begin{equation}\label{eqn:cost}
		J=K(t_0, \mathbf{x}_0, t_f, \mathbf{x}_f)+\int_{t_0}^{t_f} L(t, \mathbf{x}, \mathbf{u})~\text{d}t
		\end{equation}
		subject to the physical constraints of a dynamical system $\mathbf{f}=\dot{\mathbf{x}}(t,\mathbf{x},\mathbf{u})\in\mathbb{R}^6$ that is influenced by a bounded admissible control $\mathbf{u}\in U$. The problem of selecting the optimal control $\mathbf{u}(t)$ at every instant to minimize $J$ is infinite-dimensional in continuous time. To address this, Pontryagin's Minimum Principle (PMP) applies a Hamiltonian lift to the state space, adjoining the dynamical system with a cotangent bundle of canonical momenta called adjoint variables or the \emph{costate} $\mathbf{p}\in\mathbb{R}^6$. A scalar Hamiltonian function can be formed: 
		\begin{equation}\label{eqn:Hamiltonian}
		\mathcal{H}=\mathbf{p}^\top \mathbf{f}+L
		\end{equation}
		where $L$ is the Lagrangian (running) portion of the cost. PMP provides an analytic solution to the control selection problem that was infinite-dimensional in the original state space: 
		\begin{equation}
		\mathbf{u}^*=\arg\min_{\mathbf{u}\in U}\mathcal{H}; \qquad \mathcal{H}^*=\mathbf{p}^\top \mathbf{f}(t,\mathbf{x},\mathbf{u}^*) + L
		\end{equation}
		where we use the asterisk superscript to denote optimality. In the particular class of problems where  the running cost $L$ is not a function of the control, the optimal control takes the form of Lawden's primer vector \cite{lawdenAnalyticalMethodsOptimization2006}, which (in our minimization convention) points opposite the portion of the costate that adjoins the control-influenced states. In a Newtonian system, 
		\begin{equation}
		\mathbf{u}^* = \arg\min_{\mathbf{u}\in U} \left[\mathbf{p}_\mathbf{r}^\top \mathbf{v} + \mathbf{p}_\mathbf{v}^\top\left(\mathbf{a}_g + \mathbf{u}\right)\right] 
		\end{equation}
		where $\mathbf{u}$ is the control acceleration, either $\mathbf{a}_\text{SRP}(\alpha, \beta)$ for the sail or $\frac{T(t)}{m(t)}\hat{\mathbf{u}}$ for a conventional engine. The Hamiltonian-minimizing policy is then to direct the maximum component of control acceleration along the \emph{primer vector}, that is, $-\hat{\mathbf{p}}_\mathbf{v}=-\mathbf{p}_\mathbf{v}/\|\mathbf{p}_\mathbf{v}\|$. For a conventional engine, this is trivially accomplished by selecting $T(t)=T_\text{max}~\forall t\in[t_0, t_f]$ and directing $\hat{\mathbf{u}}=-\hat{\mathbf{p}}_\mathbf{v}$. The sail force model induces tight coupling between the direction and magnitude of the SRP force; the aforementioned inner-product-maximizing steering law is needed to direct the greatest component of effective sail acceleration along the classical primer vector; this is the premise of the solar sailing primer vector \cite{oguriSolarSailingPrimer2022}.

		
		 For either propulsion mode, the effect is that the control choice conundrum is resolved in its elimination by the costate. Subject to optimal control, the combined state-costate $\mathbf{z}=[\mathbf{x}, \mathbf{p}]^\top\in\mathbb{R}^{12}$ behaves like a ballistic particle, flowing symplectically along the vector field governed by the Euler-Lagrange equations:
		\begin{equation}\label{eqn:optimalFlow}
		\begin{split}
		\dot{\mathbf{x}} &= \frac{\partial \mathcal{H}^*}{\partial \mathbf{p}}=\mathbf{f}^*(t,\mathbf{x},\mathbf{p}), \\
		\dot{\mathbf{p}} &= -\frac{\partial \mathcal{H}^*}{\partial \mathbf{x}}=-\left(\frac{\partial \mathbf{f}^*}{\partial \mathbf{x}}\right)^\top \mathbf{p}
		\end{split}
		\end{equation}
		We note that the costate ODE is homogeneous, as others have \cite{bowerfindRapidApproximationLowThrust2024}, which implies that it can be scaled by any positive coefficient without changing the optimal control dynamics. The entire space of optimal control solutions is spanned by all orientations of $\mathbf{p}_0$, which has $5$ degrees of freedom. 
		
		If a particular cost function $J$ is to be minimized, possibly subject to constraints on the state, control, and/or time, there may exist a unique optimizing state-costate trajectory on the optimal flow. The necessary conditions for this trajectory to be an optimizer are given by the transversality conditions, which indicate only stationarity with respect to the cost. Sufficiency can be determined by the Legendre-Clebsch conditions, effectively as a second-order verification of the minimizing nature of a stationary trajectory. We refer the reader to foundational texts on this topic \cite{brysonAppliedOptimalControl1975, longuskiOptimalControlAerospace2014}, but note that we do not explicitly invoke these equations in a pointwise sense. 
		
		We have not yet specified a cost function or constraints for the optimal control problem associated with the reachable set boundary; many forms of the cost have been proposed, including the extremal state Mayer-type cost $J=-\mathbf{d}^\top \mathbf{x}_f$ (possibly subject to additional alignment constraints) \cite{nathersonStudyMethodsComputing2025}, the minimum-time Mayer cost $J=t_f$, or its relaxation into the extremal-time Lagrangian cost $J=\int_{t_0}^{t_f} \ell ~\text{d}t$ \cite{funkeReachableSetBoundary2026a}. We intentionally avoid doing so here because it reduces a topological investigation into a singleton TPBVP that must be solved and verified in a vacuum. Solving this TPBVP is notoriously difficult because the optimal control dynamics are highly sensitive; the convergent behavior of the state onto the optimal trajectory is mirrored symplectically by the divergent behavior of its canonical dual, the costate.

		\subsubsection{Topological Interpretation}\label{section:Topo}
		
		The costate, sometimes called the shadow price, is the local gradient of the optimal cost with respect to variation in the state. In the neighborhood of the final time, this gradient acts to push outward against the edge of its endpoint set, which we call the \emph{extremal manifold} $E$. The final costate, which has $5$ degrees of freedom, then forms the inward-normal space to the codimension-1 extremal manifold $E$ \cite{funkeReachableSetBoundary2026a}. This serves the same purpose as transversality or necessary conditions in establishing stationarity; it is notable that these conditions are met trivially by any pair $\mathbf{x}_0, \mathbf{p}_0$ flowed via primer vector control, i.e. it is a property of the ballistic Hamiltonian state-costate flow. 
		
		It is therefore possible to specify subspaces of the extremal manifold by systematically choosing $\mathbf{p}_f$; for example, a positional subspace $E_\mathbf{x}$ of $E$ is a 2-dimensional surface corresponding to $\mathbf{p}_{\mathbf{v},f}=\mathbf{0}$; it is the codimension-1 separatrix between reachable and unreachable positions in 3-space. The outer boundary of the union of all such slices is equivalent to the boundary of the position reachable set $\partial R_\mathbf{r}$.  Define an \emph{extremal fiber} as a one-dimensional family of endpoints on the extremal manifold $E$ that can be specified by a 5-dimensional constraint function. This could be obtained e.g. by simultaneously enforcing a subspace constraint on either the position or velocity costates together with orthogonality to an arbitrary fiber-normal vector $\hat{\mathbf{e}}_\mathcal{F}$ and a gauge constraint on the degenerate freedom in $\|\mathbf{p}_0\|$, as is done in \cite{funkeReachableSetBoundary2026a}. 
		
		Where the approach taken here diverges from \cite{funkeReachableSetBoundary2026a} is in the choice of the gauge constraint: instead of using the extremal-time transversality condition $\mathbf{p}_f^\top \mathbf{f}_f+\ell=0$, which cleaves a fiber into locally expanding, receding, and abnormal manifold components, use a unit normalization constraint $\|\mathbf{p}_0\| = 1$. 
		Transversality need not be an enforced constraint, since the optimal state-costate flow with scale-invariant costate and $\ell$ free to vary on $\mathbb{R}$ results in all trajectories flowing to endpoints on $E$ (the necessary-condition surface). Functionally, fixing $\ell$ and requiring $\mathbf{p}_f^\top \mathbf{f}_f+\ell=0$ had the effect of removing the excess degree of freedom in the costate's magnitude, but this affine chart fails as $\mathbf{p}_f^\top \mathbf{f}_f \rightarrow 0$; switching to the unit normalization constraint results in a projective chart that is singularity-free everywhere. In summary, the position isochrone fiber constraint normal to $\hat{\mathbf{z}}$ is tantamount to the necessary condition for endpoints to lie on the reachable set's $\hat{\mathbf{x}}\hat{\mathbf{y}}$-plane projection:
		\begin{equation}\label{eqn:fiber}
		\mathbf{F}\left({}^\mathcal{P}\mathbf{p}_0\right) = \begin{bmatrix}
						{}^\mathcal{P}\mathbf{p}_{\mathbf{v},f} \\
						{}^\mathcal{P}\mathbf{p}_{z,f} \\
						\|\mathbf{p}_0\| - 1
						\end{bmatrix} = \mathbf{0} \in \mathbb{R}^5
		\end{equation}
		The first 4 rows of the equation can optionally be normalized by the final costate magnitude to result in a scale-free residual. Furthermore, the constraint Jacobian is only a function of the costate mapping sensitivity $\partial \mathbf{p}_f / \partial \mathbf{p}_0$, exhibiting less cross-coupling than the formulation in \cite{funkeReachableSetBoundary2026a}.
		
				

		\subsubsection{Sufficiency Loss}\label{section:Sufficiency}
		
		Generally speaking, $E\neq \partial R$, since it is possible for E to intersect with itself. Regions of $E$ which are surrounded by other parts of $E$, i.e. regions of self-intersection, are not on the boundary of the reachable set; they could have been reached at an instant just before the final time. This is equivalent to satisfying the necessary, but not the sufficient, conditions for optimality. In the gravitational dynamics explored by this study, this sufficiency is only lost over time; in an adequately small neighborhood of the initial state and time, the dynamics are similar to the double-integrator and will not have had time to develop any of the three pathologies that result in degeneracy \cite{funkeReachableSetBoundary2026a}. These are: 
		\begin{itemize}
\item Conjugate or focal points, where the mapping from $\mathbf{p}_0$ to $\mathbf{x}_f$ loses rank. These are local phenomena that, for this dynamical system, frequently manifest as swallowtail caustics. 
\item Maxwell points, where the extremal manifold extends into itself non-locally. This manifests in strong local gravity fields, where $E$ is dragged by its orbit into multiple revolutions of a primary. It is possible for the intersecting region to pierce through to the other side, re-establishing sufficiency in the exposed boundary.
\item Regions of disjoint loops that are intersecting in the union. The position and velocity subspace slices can only become disjoint as the result of discontinuous vector field, e.g. if eclipses are considered. Additional folds within the subspace extremal manifold can develop naturally over time as the result of dynamical interaction with the vector field, resulting in disjoint loops where multiple folds develop.
		\end{itemize}
Of these three pathologies, the first two are readily seen in the CR3BP results of \cite{funkeReachableSetBoundary2026a}. There, disjoint loops could appear as a result of choosing fiber-normals $\hat{\mathbf{e}}_\mathcal{F}$ of arbitrary directions (such as an observer's line-of-sight vector), but the choice $\hat{\mathbf{e}}_\mathcal{F}=\hat{\mathbf{z}}$ always resulted in a single loop due to the lack of reachability-generating dynamics in the $z$-direction. In the ephemeris four-body problem, the gravitational and radiative influence acts out-of-plane with respect to the Earth-Moon system, which results in disjoint loops over the time horizons considered. Nevertheless, most of the reachability-generating dynamics lie in-plane with the Earth and Moon, so $\hat{\mathbf{e}}_\mathcal{F}=\hat{\mathbf{z}}$ is retained in this study; the number of disjoint loops is relatively few and can be routinely discovered in the verification process. 
		
\begin{figure*}[tbp]
    \centering
    \includegraphics[width=0.85\textwidth]{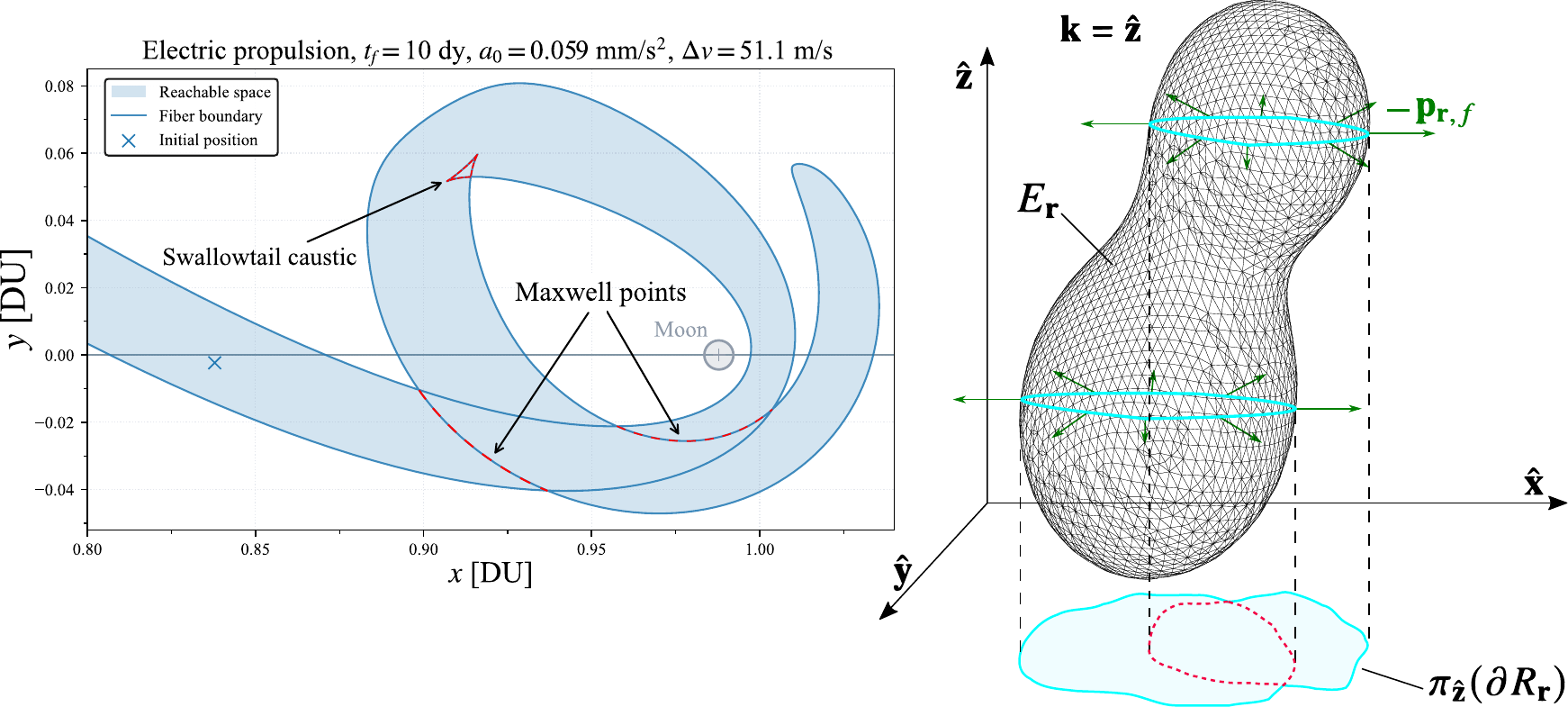}
    \caption{Notional illustration of disjoint fibers caused by multiple-fold geometry. In the projection, only non-intersecting segments belong to the reachable set boundary.}
    \label{fig:potato}
\end{figure*}		
		
		\subsubsection{Comment on Hamilton-Jacobi-Bellman Theory}
		
		In Hamilton-Jacobi-Bellman (HJB) theory, the value function's zero-level set represents the propagating reachability wavefront. As long as the wavefront boundary remains $C^1$ smooth and free of conjugate points, sufficiency is guaranteed. On the other hand, development of corners signals the loss of sufficiency. The three pathologies of sufficiency loss correspond to local corners in the wavefront, which is consistent with this behavior. For a more comprehensive mathematical basis, see \cite{cannarsaSemiconcaveFunctionsHamilton2004}, especially Remark 1.5.7 and Chapters 6-8. The approach taken in this work is effectively the `method of characteristics,' where a \emph{characteristic} refers to a single PMP trajectory terminating on the wavefront; `crossing characteristics' describes the self-intersection of this wavefront.
		
		Of particular practical value is the interpretation that the reachable set boundary cannot contain outward-facing (convex) corners, which follows from the interior sphere property \cite{cannarsaInteriorSphereProperty2006}. In the process of finding and tracing extremal fibers, the existence of external convex corners -- for example, as occur on a swallowtail -- on a completed loop always indicated the existence of an undiscovered disjoint loop that would `cover' them when found and traced. This phenomenon is illustrated in Fig. \ref{fig:nsL1_25d} below. 
\begin{figure}[H]
    \centering
    \includegraphics[width=\columnwidth]{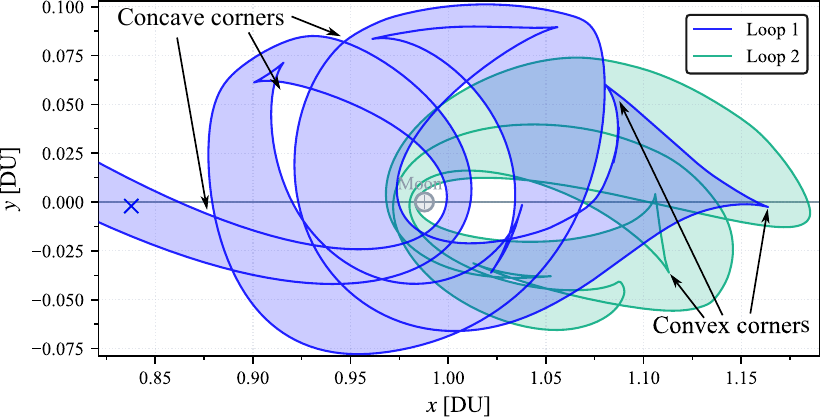}
    \caption{A second, disjoint loop appears at the 25-day time horizon; its existence is forewarned by convex corners in the first loop. Concave corners, on the other hand, are admissible on $\partial R$ but mark nearby sufficiency loss. }
    \label{fig:nsL1_25d}
\end{figure}		
		
		\subsubsection{Hard Deck Constraint Formulation}\label{section:hardDeck}
		
		Collision with the surface of the Moon is reachable for both classes of spacecraft over the time horizons considered, so it was necessary to choose how to handle this event. One option is to halt continuation along the fiber if the next endpoint would collide with the moon, and continue along the opposite direction until another collision is detected, resulting in an open fiber; this would obscure potential interior segments of the unmapped region which may collision free. Such segments would need to be found by re-seeding for admissible segments, which would remain disjoint from the rest of the isochrone, defeating one of the strengths of this continuation technique. Another option which preserves the continuity of the fiber is to ignore the Moon's surface and continue along endpoints with subselenian trajectories. If the point-mass gravitational model is retained, the resultant loop features extensive segments belonging to flybys with the Moon's point-mass singularity which are dilated by the extreme dynamical sensitivities in those regions (eventually, $E_\mathbf{r}$ washes over the singularity, generating boundary regions characterized by exotic singularity-collision trajectories). While the isochrone would remain intact, the numerical conditioning of the procedure would fluctuate wildly, and significant time would be wasted in continuation along non-physical segments of the fiber. 
		Instead of these options, it was decided to enforce a state constraint requiring the spacecraft to stay above a `hard deck' minimum altitude of $20~\text{km}$: 
		\begin{equation}
		h(t,\mathbf{r}) = \|\mathbf{r}-\mathbf{r}_{\moon}(t)\| - (1737.4~\text{km} + 20~\text{km}) \geq 0 ~~ \forall t\in[0,t_f]
		\end{equation}
		In all practical scenarios, the hard deck is touched at isolated instants in time, either at the terminal arrival time $t_f$ or at interior contact times $t_c$. As a corollary of this, all interior touch points are local minima of $h(t)$ (perilunes) and points of local tangency, leading to the conditions:
		\begin{equation}
		\begin{split}
		h(t_c, \mathbf{r}(t_c)) &= 0, \qquad \ddot{h}(t_c, \mathbf{r}(t_c)) > 0, \\
		\dot{h}(t_c, \mathbf{r}(t_c), \mathbf{v}(t_c)) &= \hat{\mathbf{n}}_c \cdot\left( \mathbf{v}(t_c)- \mathbf{v}_{\moon}(t_c)\right)=0
		\end{split}
		\end{equation}
		where $\hat{\mathbf{n}}_c = (\mathbf{r}-\mathbf{r}_{\moon}) / \| \mathbf{r}-\mathbf{r}_{\moon} \| $ is the outward unit normal at the deck contact point. Now, the indirect method incorporates the inequality state constraint $h \geq 0$ by adjoining a Karush-Kuhn-Tucker (KKT) multiplier $\nu \leq 0$. Across the contact instant $t_c$, the position costate experiences a jump discontinuity proportional to the constraint gradient $\nabla_\mathbf{x}h=[\hat{\mathbf{n}}^\top, \mathbf{0}^\top]^\top$:
		\begin{equation}
		\mathbf{p}(t_c^{+})=\mathbf{p}(t_c^{-}) - \nu \nabla_\mathbf{x} h(t_c)
		\end{equation} 
		As a result, the velocity component (and thus the control) remains continuous across the touch point, experiencing only a slope change as a result of the position-costate jump. The fiber condition gains two unknowns in $(t_c, \nu)$ and two equations in $h(t_c)=0, \dot{h}(t_c)=0$, again specifying a one-parameter family of solutions along the fiber. Deck-constrained arcs are then allowed to make up a portion of the isochrone boundary, which remains continuous and physically attainable. 
				
\section{Methodology}\label{sec:method}
The numerical methodology used to recover position isochrones mirrors the fiber-tracing pseudo-arclength continuation introduced in \cite{funkeReachableSetBoundary2026a} (Algorithm 9 and Figure 2 in that article). However, that study considered only short-horizon ($t_f=2~\text{TU}\approx8.68~\text{dy}$) SEP isochrones in CR3BP dynamics; the extension to spatial ephemeris four-body gravitation, solar sail dynamics, and time horizons beyond a synodic period ($t_f=30~\text{dy}$) introduces serious numerical challenges that saturate the capabilities of that implementation. Nevertheless, the core approach remains sound, allowing the analyst to reliably trace the exact reachable set boundary through concavities and intersections without resorting to dimensionality-cursed grid methods or approximate alternatives. In the interest of probing the capabilities and limitations of this approach, the authors explored rapid prototyping of an extensively-instrumented PALC routine with agentic artificial intelligence tools. A full accounting of the relative contribution of these tools is provided in the acknowledgments section. Full documentation of the software project is not feasible in the body of this article, although a summary will be given here. 

	\subsection{Pseudo-Arclength Continuation}
	Continuation (or homotopy) refers to a numerical method that varies a parameter to step along a family of solutions with at least one degree of freedom. In the present context, the family of solutions is the continuum of initial costates $\mathbf{p}_0$ adhering to the necessary (fiber) conditions defined by Eqn. \ref{eqn:fiber}. Fundamentally, continuation is a predictor-corrector routine: an existing solution of the family is used to form the initial guess for the next point along the family. If the family of solutions varies monotonically in some parameter, then gradually varying that parameter can be sufficient to predict and correct the next solution; this is also referred to as natural parameter continuation. Pseudo-arclength continuation addresses the problem posed by the lack of a well-suited, monotonic homotopy parameter, as applies in the present context. The predictor steps along the tangent space of the family's defining constraint space itself, and is thereby able to navigate geometrically complex paths in the continuation domain.

		\subsubsection{Charts}
		We borrow terminology from the field of differential geometry in defining a \emph{chart} as an object that represents a local coordinate representation and associated formulation of the constraint residual for tracing the same underlying one-dimensional extremal manifold $E$. A chart has the following properties: a vector of unknowns $\mathbf{q}\in\mathbb{R}^N$ and a vector residual map $\mathbf{F}(\mathbf{q})\in\mathbb{R}^{N-1}$. We have already defined a basic chart in subsections \ref{section:Indirect} and \ref{section:Topo}, which combine $\mathbf{q}={}^\mathcal{I}\mathbf{p}_0$ with the constraint formulation in Eqn. \ref{eqn:fiber}; here, $N=6$. The crucial difference between this chart and the one presented in \cite{funkeReachableSetBoundary2026a} is that this one is \emph{projective} in its choice of gauge constraint, while the other is \emph{affine}; the latter causes $\|\mathbf{p}_0\| \rightarrow \infty$ as the abnormal separatrix is approached from either the leading- or trailing-edge family, which is the root cause of disjointness in the extremal manifold. Replacing the transversality constraint with the unit-norm initial costate constraint in Eqn. \ref{eqn:fiber} makes the chart projective, rendering continuation uneventful through abnormal points. The purpose of changing charts is to achieve successful continuation in regimes where the existing chart becomes singular (as occurs with the affine chart mentioned above), ill-conditioned, or computationally inefficient to solve. In the parlance of differential geometry, the collection of charts makes up an \emph{atlas} to tractably cover the smooth extremal manifold. Table \ref{tab:charts} below summarizes the charts referenced and used in this work. 
		
	\begin{table*}[tbp]
	  \centering
	  \footnotesize
	  \caption{Continuation charts}
	  \label{tab:charts}
	  \vspace{0.6em}
	  \resizebox{\textwidth}{!}{%
	  \begin{tabular}{l c c c}
	\hline
	    \textbf{Name (Abbreviation)} & \textbf{Coordinates $\mathbf{q}$ ($N$)} & \textbf{Residuals} &  \textbf{Purpose / Regime}   \\
	\hline 
	\multicolumn{3}{l}{  \hspace{2cm}  \textbf{\color{headerblue}Unconstrained arcs}}\\
	
	    \makecell{Single Shooting (SS)}  & $\mathbf{p}_0$ (6)  & \makecell{ $\mathbf{b}_4 \begin{cases} p_{z,f}/\|\mathbf{p}_f\| \\ \mathbf{p}_{\mathbf{v},f}/\|\mathbf{p}_f\| \end{cases}$ \\ $\mathbf{p}_0^\top \mathbf{p}_0 -1$ } & \makecell{Base tier for fast continuation\\in smooth, well-conditioned regions}   \\
	    
	    \hline
	    \makecell{Sundman Single\\Shooting (SSS)}  & $\mathbf{p}_0, s$ (7)  & \makecell{ $\mathbf{b}_4$, \\  $\mathbf{p}_0^\top \mathbf{p}_0 -1$, \\ $s(t_f)-s_f$ }  & \makecell{Fallback to overcome error\\blow-up through low periapses}   \\
	    \hline
	    \makecell{Sundman Multiple\\Shooting (SMS)}  &  \makecell{ $\mathbf{p}_0, \mathbf{Y}_1 ... \mathbf{Y}_{K-1}, s$ (13$K$-6)  \\ $\mathbf{Y}_j = [t_j, \mathbf{x}_j, \mathbf{p}_j]$ } & \makecell{ $\mathbf{b}_4$, \\  $\mathbf{p}_0^\top \mathbf{p}_0 -1$, \\ $ \mathbf{Y}_{j+1}-\mathbf{Y}_j\in\mathbb{R}^{13}$, \\ $s(t_f)-s_f$ }  & \makecell{Fallback to overcome single-shooting\\noise accumulation over long horizons}   \\
	    \hline
	    \makecell{Kustaanheimo-Stiefel\\Multiple Shooting (KS)}  &  \makecell{ $\mathbf{p}_0, s, \mathbf{y}_1 ... \mathbf{y}_{K-1}$ (17$K$-10)  \\ $\mathbf{y}_j = [t_j, \boldsymbol{\zeta}_j, \boldsymbol{\xi}_j, \boldsymbol{\Xi}_j]\in\mathbb{R}^{17}$ } & \makecell{ $\mathbf{b}_4$, \\  $\mathbf{p}_0^\top \mathbf{p}_0 -1$, \\ $ \mathbf{y}_{j+1}-\mathbf{y}_j$, \\ $s(t_f)-s_f$ }  & \makecell{Fallback regularizing the $1/r^2$ dynamics\\and removing the lunar singularity}   \\
	    \hline
	    \multicolumn{3}{l}{\hspace{2cm} \textbf{\color{headerblue}Deck-constrained arcs (single shooting)}}\\
	    
	     \makecell{Interior Touch}  & $\boldsymbol{\lambda}_0, \rho, t_c, \nu$ (9)  & \makecell{ $\mathbf{b}_4$, \\ $\|\boldsymbol{\lambda}_0\|^2-1$,\\ $\rho^2+\nu^2-1$, \\ $h(t_c)$, $\dot{h}(t_c)$ }  & \makecell{Single grazing perilune at \\$20~\text{km}$ altitude at $t_c<t_f$}   \\
	    \hline
	     \makecell{Terminal Touch}  & $\boldsymbol{\lambda}_0, \rho, \nu$ (8)  & \makecell{ $\mathbf{b}_4$, \\ $\|\boldsymbol{\lambda}_0\|^2-1$,\\ $\rho^2+\nu^2-1$, \\ $h(t_f)$ }  & \makecell{Endpoint terminates on\\$20~\text{km}$ hard deck at $t_f$}   \\
	    \hline
	     \makecell{Interior and\\Terminal Touch}  & $\boldsymbol{\lambda}_0, \rho, t_c, \nu$ (9)  & \makecell{ $\mathbf{p}_{\mathbf{v},f}/\|\mathbf{p}_f\|$, \\ $\|\boldsymbol{\lambda}_0\|^2-1$,\\ $\rho^2+\nu^2-1$, \\ $h(t_c)$, $\dot{h}(t_c)$, $h(t_f)$ }  & \makecell{Endpoint terminates on\\$20~\text{km}$ hard deck at $t_f$ and \\has a constrained perilune at $t_c<t_f$}   \\
	    \hline
	     \makecell{Slack Pre-Touch}  & $t_c, \mathbf{x}_c, \boldsymbol{\lambda}_0, \omega$ (14)  & \makecell{ $\mathbf{b}_5$, \\ $h(t_c, \mathbf{x}_c), \dot{h}(t_c, \mathbf{x}_c)$,  \\ $ \|\boldsymbol{\lambda}_0\|^2 -1$, \\ $\mathbf{x}(\boldsymbol{\lambda}_0;t_c)+\omega\hat{\mathbf{p}}(t_c)-\mathbf{x}_c$ }  & \makecell{Endpoint is only sensitive to\\post-perilune trajectory ($\mathbf{x}_c\in R$)}   \\ 
	     
	    \hline
	    \hline
	  \end{tabular}%
	  }
	\end{table*}
		
	A minimum of four charts are needed to handle segments of the boundary for which the minimum-altitude (hard-deck) constraint described in subsection \ref{section:hardDeck} becomes active, which are made up of \emph{deck-touch arcs}. These correspond to four distinct scenarios which involve different treatments of the deck-constrained problem:
	\begin{itemize}
\item \textbf{Interior touch:} a single tangential graze at a non-terminal touch time $t_c \in (t_0, t_f)$. 

A naive implementation would use the chart coordinates (unknowns) $\mathbf{q}=[ \mathbf{p}_0, t_c, \nu]$ with the residuals $\mathbf{F}=[p_{z,f}/\|\mathbf{p}_f\|,\allowbreak \mathbf{p}_\mathbf{v}/\|\mathbf{p}_f\|,\allowbreak \mathbf{p}_0^\top \mathbf{p}_0 -1,\allowbreak h(t_c),\allowbreak \dot{h}(t_c)]$. However, because the system is homogeneous in the augmented multiplier $(\mathbf{p}_0, \nu)$, this chart is affine with $\nu \rightarrow \infty$ as the arc approaches the lunar equator. Instead, define a projective chart with $\mathbf{p}_0 \equiv \rho\boldsymbol{\lambda}_0, \|\boldsymbol{\lambda}_0\| = 1$ with the following definitions:
\begin{equation}\label{eqn:projectiveTouch}
\begin{split}
	\mathbf{q} &= \left[\boldsymbol{\lambda}_0, \rho, t_c, \nu \right]^\top\in\mathbb{R}^9, \\
	\mathbf{F} &= \left[\frac{p_{z,f}}{\|\mathbf{p}_f\|}, \frac{\mathbf{p}_\mathbf{v}}{\|\mathbf{p}_f\|}, \|\boldsymbol{\lambda}_0\|^2-1, \rho^2+\nu^2-1, h(t_c), \dot{h}(t_c) \right]^\top=\mathbf{0}
\end{split}
\end{equation}

In practice, these residuals are scaled to improve numerical conditioning: We use $\rho^2+\left(\frac{\nu}{300}\right)^2-1$, $100 h(t_c)$, and $10 \dot{h}(t_c)$. The multiple-shooting version of the chart partitions the pre-touch trajectory into M+2 segments (we used $M=8$ by default), with a pre-touch node $\mathbf{y}_a\in\mathbb{R}^{12}$ and a post-touch node $\mathbf{y}_b$; the final segment was left un-partitioned because it tended to be well-conditioned while moving away from the Moon. The constraint residual is appended with the usual segment continuity defects. 

The active conditions for this scenario are $h(t_c)=0$ (touch at the hard deck), $\dot{h}(t_c)=0$ (touch is a perilune), $h(t_f)>0$ (endpoint is free), with the costate jump at the deck touch $\mathbf{p}(t_c^+) = \rho \boldsymbol{\lambda}(t_c^-) - \nu(\nabla_\mathbf{r}h(t_c), \mathbf{0})$.

\item \textbf{Terminal touch:} the endpoint terminates on the hard-deck at $t=t_f$.

Use a similar chart to the interior-touch formulation, with one fewer degree of freedom:
\begin{equation}\label{eqn:terminalTouch}
\begin{split}
	\mathbf{q} &= \left[\boldsymbol{\lambda}_0, \rho, \nu\right]^\top\in\mathbb{R}^8, \\
	\mathbf{F} &= \left[\frac{p_{z,f}}{\|\mathbf{p}_f\|}, \frac{\mathbf{p}_\mathbf{v}}{\|\mathbf{p}_f\|}, \|\boldsymbol{\lambda}_0\|^2-1, \rho^2+\nu^2-1, h(t_f)\right]^\top=\mathbf{0}
\end{split}
\end{equation}

The active conditions are $h(t_f)=0$, $\dot{h}(t_f)\leq0$ (non-tangential arrival), and a terminal costate jump $\mathbf{p}(t_f) = \rho \boldsymbol{\lambda}(t_f) - \nu (\nabla_\mathbf{r}h(t_f), \mathbf{0})$.

\item \textbf{Interior and Terminal touches:} a graze at $t_c$ and the endpoint terminates on the hard-deck.

Use the same chart coordinates as the interior-touch formulation, but relax $p_{z,f}=0$:
\begin{equation}\label{eqn:interiorTerminalTouch}
\begin{split}
	\mathbf{q} &= \left[\boldsymbol{\lambda}_0, \rho, t_c, \nu \right]^\top \in\mathbb{R}^9, \\
	\mathbf{F} &= \left[h(t_f), \frac{\mathbf{p}_\mathbf{v}}{\|\mathbf{p}_f\|}, \|\boldsymbol{\lambda}_0\|^2-1, \rho^2+\nu^2-1, h(t_c), \dot{h}(t_c) \right]^\top=\mathbf{0}
\end{split}
\end{equation}

The active conditions are the union of those for the interior- and terminal-touch scenarios. 

\item  \textbf{Slack:} the pre-touch costate vanishes at $t_c<t_f$, implying $\mathbf{p}=\mathbf{0} ~\forall~t\in[t_0,t_c)$. The interior deck touch state $\mathbf{x}_c$ lies interior to the reachable set and acts as a bottleneck for trajectories to flow to the boundary; the solution is not sensitive to the pre-touch trajectory leading up to $t_c$, which is non-unique. Mechanically, the costate jump at $t_c$ restores non-triviality and determines the unique post-touch trajectory.

The active condition for a slack scenario is when $\rho\rightarrow 0$ with $t_c<t_f$. The post-touch arc starts from $\mathbf{x}_c, \mathbf{p}(t_c)=[\nabla_\mathbf{r}h(t_c), \mathbf{0}]^\top$; the touch point $\mathbf{x}_c$ need only lie inside the reachable set $R(\mathbf{x}_0, t_c)$. This is checked via a local heuristic: a slack variable $\omega\geq0$ certifies the reachability of $\mathbf{x}_c$ via $\mathbf{x}(\boldsymbol{\lambda}_0; t_c) + \omega \hat{\mathbf{p}}(t_c) = \mathbf{x}_c$, i.e., a small positive step $\omega$ along the inward-normal direction of the extremal manifold at $t_c$ should almost always place $\mathbf{x}_c\in R(\mathbf{x}_0, t_c)$. 

The chart uses:
\begin{equation}\label{eqn:slackChart}
\begin{split}
	\mathbf{q} &= \left[ t_c, \mathbf{x}_c, \boldsymbol{\lambda}_0, \omega \right]^\top \in \mathbb{R}^{14}, \\
	\mathbf{F} &= \left[ h(t_c, \mathbf{x}_c), \dot{h}(t_c, \mathbf{x}_c), \frac{p_{z,f}}{\|\mathbf{p}_f\|}, \frac{\mathbf{p}_\mathbf{v}}{\|\mathbf{p}_f\|}, \|\boldsymbol{\lambda}_0\|^2 -1, \right. \\
	&\qquad \left. \mathbf{x}(\boldsymbol{\lambda}_0;t_c)+\omega\hat{\mathbf{p}}(t_c)-\mathbf{x}_c \right]^\top=\mathbf{0}
\end{split}
\end{equation}
\end{itemize}
		
	
		\subsubsection{Corrector}
		Correction starts with an initial guess and finds a nearby initial costate $\mathbf{p}_0$ that satisfies the fiber constraint in Eqn. \ref{eqn:fiber}. This algorithm implements a four-tiered hierarchy of correction algorithms to increase the chances of success. These tiers are: 
		\begin{itemize}
		\item Single Shooting (SS) 
		\item Sundman Single Shooting (SSS)
		\item Sundman Multiple Shooting (SMS)
		\item Kustaanheimo-Stiefel Multiple Shooting (KSMS)
		\end{itemize}
		All four tiers are variations of \emph{shooting methods}, which correct iterates of the chart's free variables $\mathbf{q}$ according to sensitivity feedback from the flows of previous iterates. These sensitivities are the Jacobians of the chart's constraint function with respect to the free variables, $\mathbf{J}=\partial \mathbf{F}/\partial \mathbf{q}$. Correcting the iterate involves inverting this matrix, which can become ill-conditioned over long time horizons and for trajectories passing nearby the primaries. The four tiers implement strategies of increasing complexity to manage the conditioning of this Jacobian. As correction fails one tier, it is re-attempted with the next tier; if successful, the same tier will be retained for a small number of steps before trying simpler corrector tiers again. 
		
		\emph{Sundman regularization} performs a coordinate transformation of the time variable from physical time to Sundman time $s$, related by $dt=r_{\moon}^{1.5}ds$, which clusters integration time steps closer to perilune to reduce the contribution of integrator truncation error on the corrector performance. 
		
		\emph{Multiple shooting} partitions the trajectory into $K$ segments of equal Sundman-time-duration with unknown interior state-costate nodes $\mathbf{z}$ and total Sundman duration $s_f$, such that the free variable vector becomes $[\mathbf{p}_0^\top, \mathbf{z}^\top, s_f]^\top \in \mathbb{R}^{6+13(K-1)+1}$. For $K=24$ segments, the number of unknowns is $306$. However, the conditioning of the block-banded Jacobian can much improved over the single-shooting equivalent. 
		
		\emph{Kustaanheimo-Stiefel regularization} refers to a total coordinate transformation of the kinematic state to a lifted Hamiltonian quaternionic representation in which the Moon's singularity is regularized away and the Moon-centered dynamics approximate a linear harmonic oscillator. We adopt the method presented by \cite{oguriRegularizationCircularRestricted2024, oguriGlobalRegularizationSpatial2026}, but keep the Sundman time regularization introduced here. We don't integrate the equations of motion in KS coordinates since its main benefits aren't realized; we constrain away collision trajectories and stop at a fixed physical-time horizon. Only the node-matching occurs in KS coordinates, which we found improves both shooting conditioning and defect magnitude near perilune at the cost of more computation. 
		
		Instead of solving the update equation via right pseudo-inverse of the constraint Jacobian until the $L_2$ norm of the augmented constraint falls below a threshold tolerance, the constraint is partitioned into blocks and checked separately. These blocks correspond to:
		\begin{enumerate}
\item The normalized fiber residual, 
$$\mathbf{F}_\text{fiber}=\frac{1}{\|\mathbf{p}(t_f)\|}\begin{bmatrix}p_z(t_f) \\ \mathbf{p}_{\mathbf{v}}(t_f)\end{bmatrix}$$
where acceptance is governed by $\|\mathbf{F}_\text{fiber}(\mathbf{p}_0)\|_\infty < \texttt{tol}$. The acceptance threshold is $\texttt{tol}=\texttt{1e-5}$ (although the median fiber residual was about $\texttt{1e-11}$ and $\texttt{5e-8}$ at the 99th percentile),
\item The costate norm and arclength step error, with a tolerance of \texttt{1e-12}, and
\item Any multiple-shooting node continuity defects, scaled by node costate magnitude, are measured against a separate tolerance.
\end{enumerate}
If the attempt fails to meet the block-wise tolerances after 8 iterations, the corrector diagnoses the observed behavior as attributable to either divergence (residual grew by more than a factor of 10 or the integrator failed) or the integration noise floor (fiber residual reached $<10^{-6}$ but stalled above \texttt{tol}).

		\subsubsection{Predictor}
		
		The predictor uses the single-shooting Jacobian (or its Schur-reduced equivalent from the multiple shooting tiers) to compute the unit tangent vector $\mathbf{t}=\text{null}(\mathbf{J})$, ensuring $\mathbf{t}^\top \mathbf{t}\geq0$ to prevent backtracking. A multiple-lane step fan is used to reduce the likelihood of failing due to a single poorly-chosen step: depending on the number $M$ of available CPU or GPU cores, $M$ simultaneous step sizes will be attempted in parallel. The first converged lane will terminate the others and advance the algorithm. 
		
		The predictor guesses the next endpoint at $j+1$ based on a linear extrapolation along $\mathbf{t}_j$, i.e. $\Delta \mathbf{p}_j=d_j \mathbf{t}$, unless the turn from the previous initial costate iterate varied by more than an angular threshold (we used $1\degree$); in this case, the predictor adopts a quadratic step based on the estimated local curvature. 
		
		For the multiple-shooting corrector tiers, the predicted segments are sometimes initialized based on the flow of a single physical-time IVP with Sundman time appended as a thirteenth state variable, allowing the corrector to start with zero interior continuity defects. It was found that this was useful when the condition number $\text{cond}(\mathbf{J})<10^5$, but that single-shot IVP flow with a guessed $\mathbf{p}_0$ diverged wildly for more ill-conditioned Jacobians, which became counterproductive to convergence. 
		
		\subsubsection{Robustness \& Recovery}
		Beyond checking the constraint residual's magnitude, the algorithm implements various other guards to defend against deleterious eventualities in the continuation procedure. One such event is a `branch jump,' which is liable to happen when the $\mathbf{p}_0$ solution family curve runs within very small distances of itself; unconstrained Newton steps can easily hop across a strand or hairpin turn. Six geometric guards check that the continuation procedure remains on track:
		\begin{enumerate}
\item \textbf{Drift guard:} enforce $\|\mathbf{p}_{0,j} - \mathbf{p}_{0,j}^\text{pred}\| \leq 0.5d_j$. This is relaxed under certain conditions, such as when the offset lies in the plane of the tangent turn. 
\item \textbf{Tangent turn:} enforce $\mathbf{t}_\text{new}^\top \mathbf{t}_\text{prev} \geq \cos(30\degree)$. Can be relaxed if the state-space continuation is quiescent. 
\item \textbf{Orientation:} enforce $\text{sign}\det \left[ \mathbf{J}, \mathbf{t}_\text{new}^\top\right]^\top = \text{sign}\det \left[ \mathbf{J} , \mathbf{t}_\text{prev}^\top\right]^\top$. When the condition number of the shooting Jacobian is high, the smallest singular value becomes noisy and causes this determinant to flip. 
\item \textbf{Conditioning:} enforce $0.5 < \text{cond}(\mathbf{J}_\text{new}) / \text{cond}(\mathbf{J}_\text{prev}) < 2.0$. Rapid changes in the condition number are associated with branch hops. 
\item \textbf{Endpoint Gap:} enforce $\|\Delta\mathbf{r}_f\| \leq \text{MAXSTEP}$, which is by default $3\times$ the target spacing. 
\item \textbf{Midpoint Skip:} enforce $\|\Delta \mathbf{r}_f\| / \Delta d $ change of $< 3\times$. 
\end{enumerate}

		When continuation approaches a non-smooth portion of the endpoint map, steps can shrink towards the stepsize collapse failure mode at $d_\text{min}=10^{-7}$. Before succumbing to this failure, a cascade of interventions (`stall rescues') are attempted: 
		
		\begin{enumerate}
\item \textbf{Collocation:} Abandon the Schur reduction and continue in the full $306$-dimensional scaled shooting metric (or via Gauss-Lobatto collocation projected back onto the Sundman Multiple Shooting chart via normal-flow Gauss-Newton). 
\item \textbf{Tangent refresh:} At high condition numbers of the shooting Jacobian, the stored tangent $\mathbf{t}$ can become stale or corrupted by noise. Recompute a fresh null vector and form the secant of the last two solutions ($\mathbf{p}_{0,j-1}-\mathbf{p}_{0,j-2}$); try steps of varying size along each if they differ from $\mathbf{t}$ by more than 3 degrees. 
\item \textbf{Leap ladder:} Occasionally, the family exhibits a local kink but is smooth again on the other side. Try a ladder of larger step sizes ($\texttt{1e-4}, \texttt{3e-4}, \texttt{1e-3}, \texttt{3e-3}, \texttt{1e-2}$) across all tiers with relaxed guards. 
\item \textbf{Corner turns:} If the tangent has been turning by more than 5 degrees between the last two solutions, it could be progressing into a sharp corner where a linear step along $\mathbf{t}$ can fall outside the Newton basin of the next iterate. Extract the turning plane normal $\mathbf{i}\propto \Delta \mathbf{t}-(\Delta \mathbf{t}^\top \mathbf{t})\mathbf{t}, ~ \Delta \mathbf{t} \equiv \mathbf{t}_{j-1}-\mathbf{t}_{j-2}$ and take small steps (~$\texttt{1e-6}$) rotated by $\phi \in \{20\degree, 45\degree, 70\degree, 90\degree\}$ in the $\mathbf{t}$-$\mathbf{i}$ plane, rejecting points that land back on an already-traced branch. 
\end{enumerate}

If none of the rescue attempts succeeds, the continuation halts along that direction, returns to the initial seed, and begins continuation along the reverse branch in an attempt to join with the stalled forward branch from the other direction.

		\subsubsection{Other Numerical Considerations}
	
	\begin{itemize}
\item \textbf{Initialization:} The difficulty of finding the first seed on an isochrone loop is comparable to solving the classic TPBVP of the indirect method. Our approach to warm-starting this process is to first seed a small-time-horizon isochrone at 1 day (where Newton basins are large) by correcting an IVP endpoint from the adjoint method, then use pseudo-arclength continuation in the time horizon $t_f$ to advance the seed forward in time to the desired time horizon. This is effectively the method presented in \cite{brewReachabilitySubspaceExploration2017, brewUsingSampleBasedContinuation2019}. This formulation is given by the free variables and constraint residual function below:
	\begin{equation}\label{eqn:horizonPALC}
	\begin{split}
		\mathbf{q} &= \left[\mathbf{p}_0^\top, t_f\right]^\top \in \mathbb{R}^7, \\
		\mathbf{F} &= \left[\frac{p_{z,f}}{\|\mathbf{p}_f\|}, \frac{\mathbf{p}_\mathbf{v}^\top}{\|\mathbf{p}_f\|}, \frac{p_{x,f}\sin\theta - p_{y,f}\cos\theta}{\|\mathbf{p}_f\|},\right. \\
		&\left.\qquad \mathbf{p}_0^\top \mathbf{p}_0 - 1 \right]^\top=\mathbf{0}\in\mathbb{R}^6
	\end{split}
	\end{equation}
	where the angle $\theta$ is the $xy$-plane angle of the initial seed measured relative to the initial condition, a gauge choice which is intended to encourage the continuation to follow an outward radial path. Alternative methods of initialization that don't involve time-horizon continuation include correcting the converged results of IMF at the intended horizon or refining adjoint method IVP solutions using the method described in subsection \ref{section:verification}. These methods are preferable for seeding disjoint loops that develop over longer time horizons, as they are not connected to the main loop that is discovered and explored using time-horizon continuation. 
	
\item \textbf{Retrace detection and loop closure:} The algorithm detects whether it is retracing already-found solutions by comparing the incoming solutions for $\mathbf{p}_0$ against a polynomial fit of previous solutions. This comparison is tipped off by predictor tangent turn angles exceeding the corner classification threshold of $30\degree$, which causes the next $400$ solutions to be monitored in this manner. If solutions fall within $5\%$ of the segment length from the polynomial fit with near-opposite tangent direction ($\mathbf{t}_i^\top \mathbf{t}_j < -0.5$), the algorithm decides that the continuation has reversed along the branch. All solutions leading up to the corner are dropped and the stall recovery cascade is triggered. 

Another way that existing solutions can be retraced is upon loop closure, where the algorithm has completed a full `lap' around the isochrone. This can either occur in a single (forward) direction, or bidirectionally where the forward branch stalled and the reverse branch has succeeded in the other direction. Candidate closures are identified by proximity in both costate and state space together with near-alignment (or anti-alignment, in the case of bidirectional closure) of the associated tangent directions. If closure is detected, overlapping solutions are trimmed and the algorithm halts the continuation.

\item \textbf{Refinement:} After a loop is closed, the algorithm begins curating the continuation points for proper positional spacing. While a target spacing is provided, a minimum spacing can also be specified (default $10~\text{km}$). Where gaps exceed the target spacing, localized continuation is launched in parallel to close the gaps. Where the sampling exceeds the target positional separation, points are removed from the exported endpoint archive. The archive contains the curated points and dense interpolations of each endpoint's associated trajectory. 

\end{itemize}
	
	\subsection{Verification \& Loop Discovery}\label{section:verification}
	Isochrone verification seeks to ensure that the discovered isochrones are fully inclusive of the $\hat{\mathbf{x}}\hat{\mathbf{y}}$-projection of any other trajectory flowed to that time horizon. The methods used here are essentially informed Monte-Carlo sampling over large batches of primer-steered extremal trajectories. We use the adjoint method of \cite{nathersonStudyMethodsComputing2025} modified to improve morphological exploration in these highly nonlinear dynamics and the indirect multistage formulation of \cite{patelRapidAutomaticReachability2023} modified for solar sail dynamics.
		
		\subsubsection{Batch-IVP Monte Carlo Sampling}
		The optimal control problem TPBVP described in subsection \ref{section:Indirect} can be relaxed into an initial value problem (IVP) by removing the terminal state constraint $\mathbf{x}(t_f)=\mathbf{x}_{f, \text{des}}$. Since the transversality conditions are trivially satisfied by the flow in Eqn. \ref{eqn:optimalFlow}, any choice of $\mathbf{p}_0\in S^5$ results in a corresponding $\mathbf{x}_f\in E$ upon integration with the initial state according to the primer policy's flow. The `adjoint method' of \cite{nathersonStudyMethodsComputing2025} involves randomly sampling a large batch of $\mathbf{p}_0$ from a uniform distribution on $S^5$ and flowing in parallel to sample $E$. In the linearized relative-motion dynamics and time horizons considered in that work, $E=\partial R$, serving their purpose of investigating the reachable set's morphology. For cislunar reachable sets, two phenomena are observed: First, that most IVP endpoints fall in the interior of the position isochrone due to lack of subspace control (i.e., the distribution of $\mathbf{p}_f$); and second, that the endpoints exhibit strong clustering into certain regions of isochrone due to the powerful nonlinear warping effects of the dynamics. Nevertheless, the imposition of primer vector control makes the endpoints much stronger predictors of extremal trajectories than suboptimal or heuristic steering policies. Thus, this method is a type of informed Monte-Carlo method that is fast and embarrassingly parallel, making it a practical verification tool: If any (non-deck-violating) IVP endpoint projection falls outside those of the closed isochrones, other undiscovered disjoint loops must exist. The drawback of this technique is that it rests on sampling; it can reveal the existence of missing loops, but it can't certify that no more exist. This is somewhat mitigated with finer control over sampling, which will be covered next.
		
		It is worth noting that \cite{bowerfindRapidApproximationLowThrust2024}, \cite{nathersonStudyMethodsComputing2025}, and \cite{araiRobustInterplanetaryTrajectory2026a} use hyperspherical interior-angle sampling, whereas \cite{funkeReachableSetBoundary2026a} uses Marsaglia's algorithm. This work uses an Owen-scrambled Sobol' sequence \cite{sobolDistributionPointsCube1967, owenScramblingSobolNiederreiter1998} mapped through the inverse normal CDF and normalized onto $S^5$ (i.e. the Gaussian method of Muller and Marsaglia \cite{mullerNoteMethodGenerating1959, marsagliaChoosingPointSurface1972}), resulting in more uniformly distributed samples on $S^5$ by various metrics, e.g. the Riesz electrostatic potential energy metric \cite{hardinMinimalRieszEnergy2005}. Both of these normalized-Gaussian algorithms significantly outperform uniform interior-angle sampling; also, spurious clustering around the poles might give the impression of structure where there is none. 
		
		\subsubsection{Sensitivity-Coloring \& Fold-Marching}
		The distributional control of $\mathbf{p}_f$ when sampling a uniform distribution of $\mathbf{p}_0$ can be improved by choosing a different distribution from which to draw initial costates. The shape of this distribution strongly influences where on $E$ the trajectories flow. A systematic way to encourage flow to specific regions on $E$ is to use the sensitivity of a nearby endpoint to its initial costate, the Jacobian $\mathbf{J}=\partial \mathbf{x}_f / \partial \mathbf{p}_0$ to first order, to color the draw distribution. A basic implementation of this uses: 
		\begin{equation}
		\begin{split}
		\mathbf{p}_\text{sample} &= \cos{\|\boldsymbol{\Omega}\|}\,\mathbf{p}+\frac{\sin\|\boldsymbol{\Omega}\|}{\|\boldsymbol{\Omega}\|}\mathbf{B}\boldsymbol{\Omega}, \quad \boldsymbol{\Omega}=s\mathbf{V}\boldsymbol{\Sigma}^\dagger z, \\
		z &\sim \mathcal{N}(0,\mathbf{I}_5), \quad \mathbf{J}\mathbf{B}=\mathbf{U}\boldsymbol{\Sigma}\mathbf{V}^\top, \quad \mathbf{B}=\text{null}(\mathbf{p}^\top)
		\end{split}
		\end{equation}
		where $\mathbf{B}\in\mathbb{R}^{6\times5}$ removes the costate's scale gauge freedom, $\mathbf{U}\boldsymbol{\Sigma}\mathbf{V}^\top$ is the thin singular-value decomposition (SVD) of $\mathbf{J} \mathbf{B} $, and $s$ is the standard deviation multiplier. Further fine-tuning can involve the addition of bias, SVD damping, weighting, and second-order shaping using the endpoint Hessian.  Drawing from the sensitivity-colored distribution proved to be an effective way to explore and verify otherwise poorly-sampled regions of the isochrone interior with the batch-IVP method. 
		
		In the event that a verification endpoint lands outside the isochrone boundary, it can be used to seed the unknown loop. While immediate correction of the endpoint is unlikely to be successful due to small correction convergence basins at long time horizons, it can be `marched' toward the boundary by using its first-order state-costate sensitivity. Since our fiber condition causes endpoint mapping to the $\hat{\mathbf{x}}\hat{\mathbf{y}}$-plane, define $\mathbf{J}_{xy}\in\mathbb{R}^{2\times6}$ as the first two rows of the state-costate Jacobian. Choose a march direction $\mathbf{d}\in\mathbb{R}^2$ and a step size $h$. Then, the target point is $\mathbf{x}_{xy, \text{tgt}} = \mathbf{x}_{xy}(\mathbf{p}_0) + h \mathbf{d}$. Iteratively update the initial costate until convergence using:
		\begin{equation}
		\begin{split}
		\mathbf{p}_0 &= \frac{\mathbf{p}_0 + \delta \mathbf{p}_0}{\|\mathbf{p}_0 + \delta \mathbf{p}_0\|}, \\
		\delta \mathbf{p}_0 &= \mathbf{B}(\mathbf{J}_{xy}\mathbf{B})^\dagger \left(\mathbf{x}_{xy, \text{tgt}} - \mathbf{x}_{xy}(\mathbf{p}_0)\right)
		\end{split}
\end{equation}
		As a marched endpoint approaches the boundary, it eventually enters the multiple-shooting convergence basin and can be corrected into the seed for the missing loop. 
		
		
		\subsubsection{Solar Sailing Indirect Multistage Formulation}
		
		A useful alternative verification algorithm can be found in the indirect multistage formulation (IMF)\cite{patelRapidAutomaticReachability2023, bowerfindRapidApproximationLowThrust2024}, which formulates the control as a discrete sequence of piecewise-constant (zero-order-hold) thrust arcs. The control selection problem is eliminated by the costate, similarly to the continuous indirect formulation; however, the constant stage control minimizes the Hamiltonian over each held arc instead of a point-wise fashion. The IMF algorithm detailed in \cite{patelRapidAutomaticReachability2023} samples and back-propagates final costates and associated stage controls using the sensitivities computed along a ballistic reference trajectory; the first step of this algorithm is equivalent to the `fast first order estimate' (FFOE) referred to in \cite{bowerfindRapidApproximationLowThrust2024, fossReachabilityAnalysisLowThrust2026, funkeReachableSetBoundary2026a}. The reference trajectory is updated with the re-integrated forward trajectory, and the procedure is repeated until the update settles. In the present context, this algorithm's strength is its ability to restrict the subspace of $\mathbf{p}_f$ by construction, which complements the shortcoming of the adjoint method. However, the IMF method exhibits similar clustering and coverage problems in the highly-nonlinear multi-body gravitational dynamics, and is significantly more computationally intensive than the adjoint method. 
		
		The IMF algorithm can be extended to solar sail dynamics with a few modifications. First, the reference trajectory must be changed, since an attitude-constrained solar sail cannot access ballistic motion. Similarly to our approach for initial conditions with respect to Lagrange point dynamical equivalents, we use the $\alpha=0$ (face-on to the sun line) reference for a virtual sail with $0.9 a_c$ (``$90\%$ saturation''), which places the reference just inside the sail's $\alpha_\text{max}$-constrained force envelope. The reference is thus finite-time accessible from every direction. Second, the sensitivities must be computed based on the sail's force model instead of the standard low-thrust implementation described in \cite{patelRapidAutomaticReachability2023}; however, the same mathematical recipe applies, reproduced here for convenience:
		\begin{equation}\label{eqn:IMFp1}
		\begin{split}
		\mathbf{x}_{k+1} &= \Phi_k (\mathbf{x}_k, \mathbf{q}_k), \quad \mathbf{q}_k = \mathbf{n}(\alpha, \beta)\cos^2(\alpha), \\
		\mathbf{A}_k &= \frac{\partial \Phi_k}{\partial \mathbf{x}_k}, \quad \mathbf{G}_k=\frac{\partial\Phi_k}{\partial \mathbf{q}_k}
		\end{split}
\end{equation}
		These sensitivities are obtained via \texttt{JAX} automatic differentiation of the propagation with the \texttt{Diffrax Dopri8} ODE integrator. Then, pull costates backward and update all stage controls:
		\begin{equation}\label{eqn:IMFp2}
		\begin{split}
		\mathbf{p}_k &= \mathbf{A}_k^\top \mathbf{p}_{k+1}, \quad \mathbf{w}_k = \mathbf{G}_k^\top \mathbf{p}_{k+1}, \\
		\mathbf{u}_k &= \arg\min_{\mathbf{u}\in U} \mathbf{w}_k^\top \mathbf{q}(\mathbf{u}), \quad \mathbf{u}\triangleq (\alpha, \beta)
		\end{split}
\end{equation}
		In our verification implementation, we perform five updates after the initial FFOE and retain both converged and unconverged iterates. 

	\subsection{Reachable Set Distillation}
	
	As described in subsection \ref{section:Sufficiency}, the position reachable set $R_\mathbf{x}$ is made up only of those segments that satisfy both necessary and sufficient optimality conditions, and those conditions are succinctly mapped to the geometric conditions:
	\begin{itemize}
	\item \textbf{Necessary}: Points on $\partial R$ must be points on the extremal manifold $E$.
	\item \textbf{Sufficient}: Points on $\partial R$ must not lie in an interior (self-intersecting) segment of $E$.
\end{itemize}
	The following procedure is a practical method of distilling the $xy$-projection of $E_\mathbf{x}$ into $R_\mathbf{x}$:
	\begin{enumerate}
\item Plot each isochrone loop's $xy$-projection.
\item Segment each closed loop into enclosed areas. 
\item Assign fill only to areas with non-zero winding number. This avoids treating enclosed non-reachable regions as reachable. 
\item Union the resulting areas across all disjoint loops. 
\end{enumerate}
	The resultant filled region is the interior of the reachable set, and unfilled regions (possibly enclosed by filled regions) remain unreachable at that particular time horizon. The boundary between unfilled and filled regions is equivalent to the boundary of $R$ in its projection.
	
	\subsection{Numerical Implementation}
	
	The computer simulation of the scenarios presented in Section \ref{section:Results} was written in Python 3.12 and makes extensive use of the \texttt{JAX} library (using $\texttt{float64}$ precision) for just-in-time compilation, automatic differentiation, and GPU support. The \texttt{Dopri8} integrator provided by the \texttt{Diffrax} library is used for numerical ODE integration, and used a relative tolerance of $\texttt{1e-13}$ and an absolute tolerance of $\texttt{1e-15}$ for orbit propagation. Most simulations were performed on a computing cluster of 4 AMD EPYC 7763 64-core processors and 4 NVIDIA A100 GPUs. A benchmark of the continuation performance is shown in Table \ref{tab:continuation_benchmarks} and Fig. \ref{fig:benchmark} below.

\begin{table*}[tbp]
\centering
\footnotesize
\caption{Isochrone Boundary Continuation Runtime Benchmarks across Horizons and Scenarios}
\label{tab:continuation_benchmarks}
\begin{tabular}{@{}llrrrrrr@{}}
\toprule
\textbf{Scenario} & \textbf{Horizon} & \textbf{Points} & \textbf{Steps} & \multicolumn{2}{c}{\textbf{Wall Time}} & \textbf{Perimeter} & \textbf{Cont.~Rate} \\
\cmidrule(lr){5-6}
 & & & & \textbf{(min)} & \textbf{(h)} & \textbf{(km)} & \textbf{(km/min)} \\
\midrule
\makecell{NEA Scout, \\90\% sail-$L_2$}
 & 5d & 232 & 423 & 1.75 & 0.03 & 15,751 & 9,001 \\
 & 10d & 263 & 733 & 1.90 & 0.03 & 153,985 & 81,045 \\
 & 15d & 539 & 2,082 & 4.23 & 0.07 & 854,756 & 201,911 \\
 & 20d & 772 & 5,038 & 10.17 & 0.17 & 2,065,860 & 203,199 \\
 & 25d & 1,639 & 12,186 & 46.10 & 0.77 & 4,352,299 & 94,410 \\
 & \textbf{30d (C1+C2)} & \textbf{2,977} & \textbf{22,741} & \textbf{350.23} & \textbf{5.84} & \textbf{8,073,641} & \textbf{23,052} \\
\addlinespace
\makecell{NEA Scout, \\90\% sail-$L_1$}
 & 5d & 261 & 365 & 1.03 & 0.02 & 21,893 & 21,187 \\
 & 10d & 602 & 1,296 & 6.10 & 0.10 & 360,041 & 59,023 \\
 & 15d & 1,201 & 4,234 & 34.15 & 0.57 & 1,554,551 & 45,526 \\
 & 20d & 1,944 & 9,261 & 90.37 & 1.51 & 2,711,623 & 30,006 \\
 & 25d & 1,864 & 12,045 & 80.30 & 1.34 & 3,152,074 & 39,254 \\
 & \textbf{30d (C1+C2)} & \textbf{4,615} & \textbf{30,280} & \textbf{323.13} & \textbf{5.39} & \textbf{6,015,189} & \textbf{18,615} \\
\addlinespace
\makecell{Vanguard, \\90\% sail-$L_1$}
 & 5d & 271 & 372 & 0.92 & 0.02 & 16,199 & 17,672 \\
 & 10d & 542 & 1,172 & 5.38 & 0.09 & 316,691 & 58,827 \\
 & 15d & 1,035 & 3,284 & 21.58 & 0.36 & 1,239,406 & 57,424 \\
 & 20d & 1,725 & 8,108 & 59.83 & 1.00 & 2,583,623 & 43,181 \\
 & 25d & 2,558 & 11,973 & 110.83 & 1.85 & 3,321,400 & 29,967 \\
 & \textbf{30d (C1+C2)} & \textbf{3,703} & \textbf{22,738} & \textbf{241.71} & \textbf{4.03} & \textbf{5,105,667} & \textbf{21,123} \\
\bottomrule
\end{tabular}%
\end{table*}
	
\begin{figure*}[tbp]
    \centering
    \includegraphics[width=0.9\textwidth]{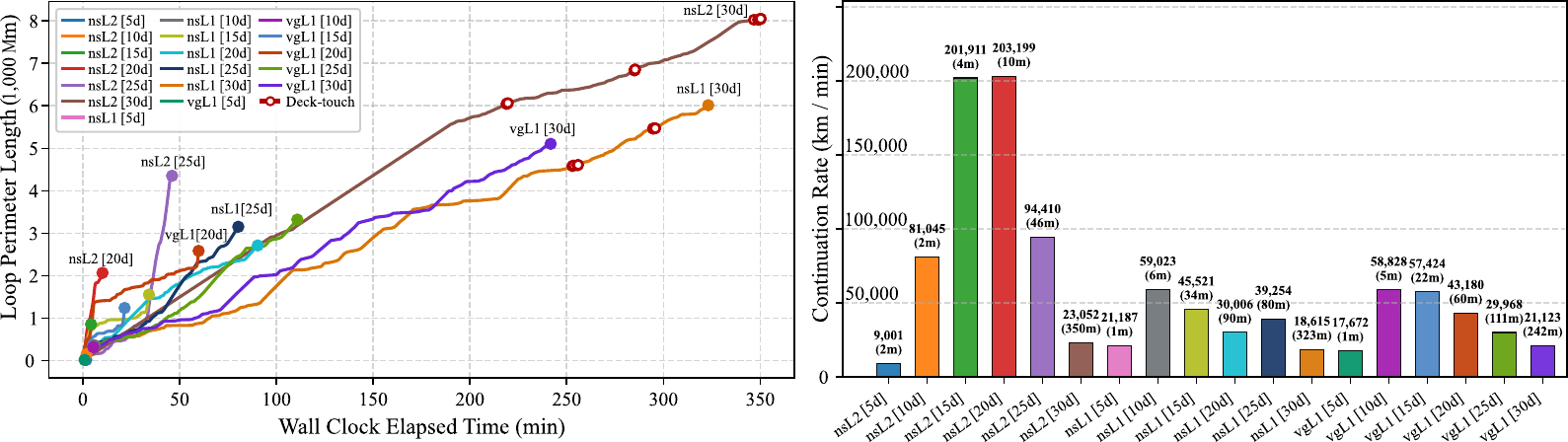}
    \caption{Benchmark results of continuation algorithm progress against wall-clock time. All runs were allocated a dedicated GPU device. }
    \label{fig:benchmark}
\end{figure*}

\section{Results \& Discussion}\label{section:Results}

The simulated scenarios model the three solar sail performance point designs listed in Table \ref{tab:sailcraft_parameters} and the solar-electric propulsion engine detailed in subsection \ref{section:sepForceModel}. The initial conditions for each scenario occur at rest in frame $\mathcal{P}$ and located at either the ballistic, $75\%$-, or $90\%$-saturation sail-augmented $L_1$ and $L_2$ DEs at the epoch $t_0=$ 01 Jan 2030 00:00:00 barycentric dynamical time. While 75\% saturation is feasible for NEA Scout and Vanguard, this set point sits outside Solar Cruiser's $\alpha_\text{max}$-constrained force envelope, i.e. below the radial acceleration ratio $\cos^3\alpha_\text{max}$ at the cone angle limit; for this reason, we use the 90\% saturation set point to compare between the three.

 In the plots of this section, the distance units (DU) correspond to Earth-Moon separation at the final time horizon. Recall that positions expressed in the pulsating frame $\mathcal{P}$ are normalized by the instantaneous Earth-Moon separation $r_{\oplus\to\moon}(t)$, fixing the moon at $x = 1-\mu_{\moon}/\mu^*$. All $\mathcal{P}$-frame plots at horizon $t_f$ are therefore in units of $r_{\oplus\to\moon}(t_f)$ (e.g., $\approx 371{,}500$~km at $t_f = 31$~Jan~2030); reported areas and lengths are converted to kilometers using this same instantaneous scale.

First, the general evolution of the baseline solar sail (NEA Scout) is explored in subsection \ref{section:res1}. Then, the three solar sail point designs from the $L_1$ initial condition are compared with each other in subsection \ref{section:res2}, granting insight into the trade-off between deployed sail area and attitude constraints under ideal reflection. Then, ideal- and non-ideal-reflection isochrones for the Solar Cruiser point design are overlaid and compared in subsection \ref{section:res3}. Finally, a comparison between NEA Scout and the SEP spacecraft is carried out in subsection \ref{section:res4}.

	\subsection{Evolution of $L_1$ and $L_2$ Isochrones}\label{section:res1}
	
	The 30-day isochrone for the NEA Scout point design ($a_c=0.05~\text{mm/s}^2, \alpha_\text{max}=45\degree$) starting from its $75\%$-saturation sail-augmented ($\alpha=0\degree$) $L_1$ DE is shown in Fig. \ref{fig:nsL1_30dv2} below. The extremal manifold associated with the $\mathbf{p}_0$ continuation shown in the left-hand column corresponds to the necessary-condition-satisfying (stationary) PMP manifold, tracing over $3490~\text{Mm}$ of perimeter, most of which lies in self-intersecting tangles in the Moon region. One disjoint loop was discovered; it bifurcates from the main loop prior to the 25-day horizon and contains both of the lobes developing transport through the $L_2$ gateway. The union of enclosed regions yields the reachable set projection shown in the right-hand column. 
	
\begin{figure*}[tbp]
    \centering
    \includegraphics[width=0.8\textwidth]{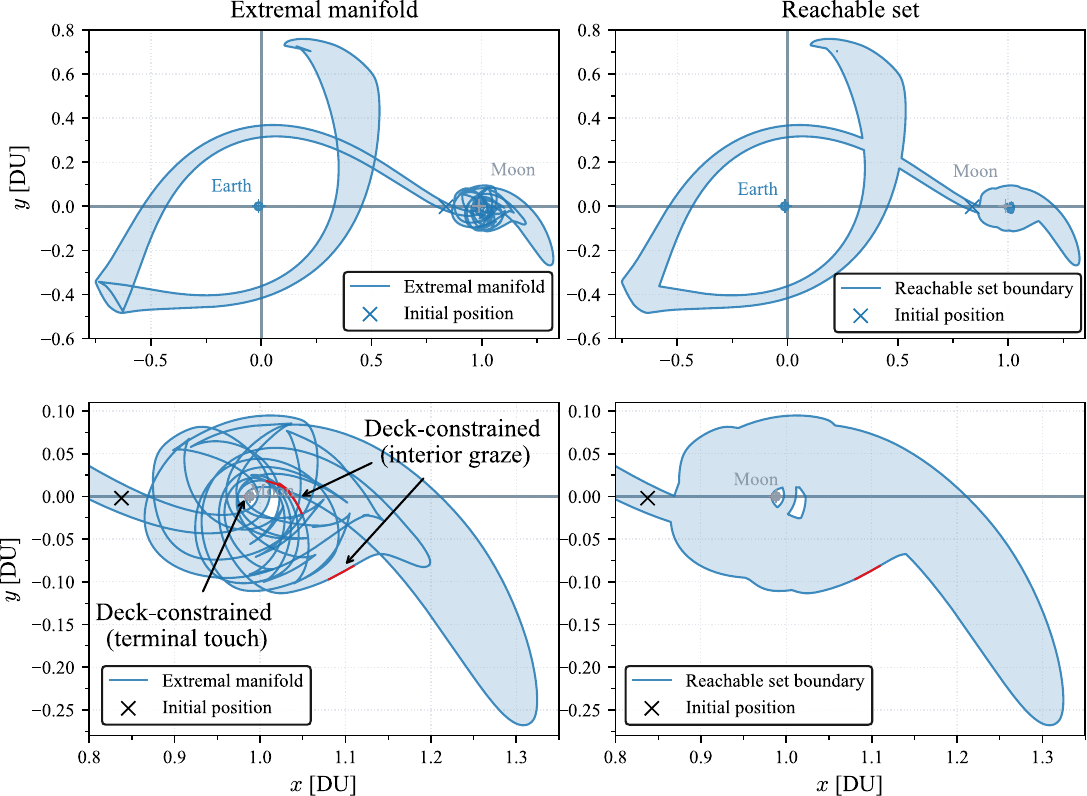}
    \caption{30-day position isochrone of NEA Scout solar sail beginning from the 90\%-saturation $L_1$ dynamical equivalent on 01-01-2030 00:00 TDB. (Left) Union of 2 extremal manifold loops. (Right) Distilled reachable set projection.}
    \label{fig:nsL1_30dv2}
\end{figure*}		

Whereas the first $L_2$-transiting lobe describes the earliest available transfer archetype, the second lobe is associated with a different transfer archetype that features an additional revolution of the Moon; this is an example of how the extremal manifold encodes potentially useful information about complex transport that is otherwise unclear from the reachable set distillation. The projection features interior unreachable regions near the Moon and altitude-constrained boundary points with both terminal and interior contacts. 

The same NEA Scout point design was initialized from the $90\%$-saturation sail-augmented $L_1$ and $L_2$ DEs and its isochrones were traced every 5 days until the 30-day horizon, showing how these reachable sets evolve over time. This evolution is shown in Fig. \ref{fig:nsL1_nsL2} below. The immediate vicinity of both initial positions are seen to remain reachable over time, as evidence by non-zero thickness of the reachable set in these regions; this points to the existence of a dense continuum of admissible bounded trajectories for both equilibria. The shape of the 5-day isochrone resembles the projected image of the admissible control set's relaxation into a convex volume; over time, this shape is stretched along the unstable-eigenvector directions of each equilibrium point and grows according to its capacity to change the system's energy. This broad geometric interpretation is reminiscent of the approximate reachable set propagation method using polynomial zonotopes and Minkowski operations, appearing in e.g. \cite{fossReachabilityAnalysisLowThrust2026, patelSetBasedReachabilityLowThrust2025}.

\begin{figure*}[tbp]
    \centering
    \includegraphics[width=0.8\textwidth]{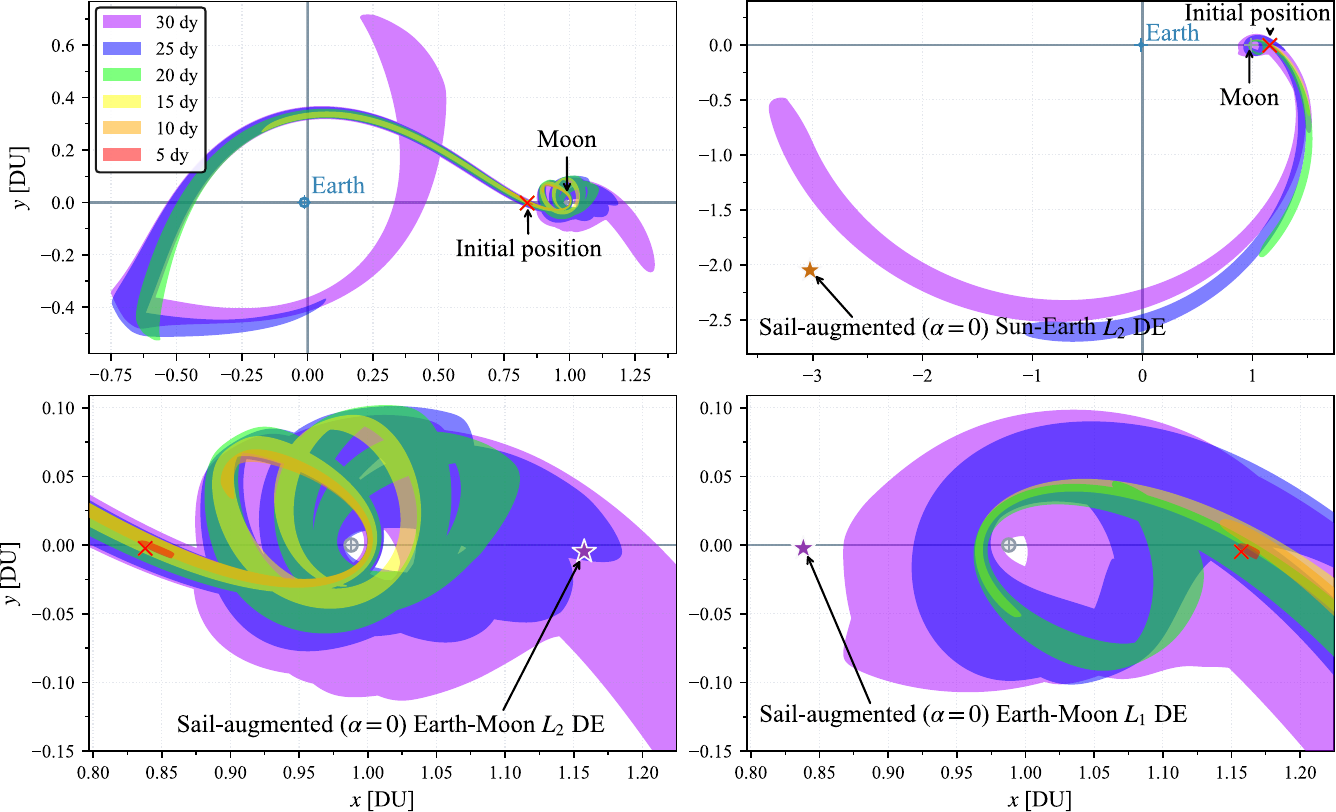}
    \caption{Evolution of NEA Scout isochrones from 75\%-saturation sail-augmented equilibria over 30 days. (Left) starting from the $L_1$ DE. (Right) starting from the $L_2$ DE.}
    \label{fig:nsL1_nsL2}
\end{figure*}	

The shape of these isochrones allows three statements to be made about transfers under these initial conditions: the $L_2$ DE vicinity is reachable within 25 days from the $L_1$ DE, but neither the $L_1$ DE nor the Sun-Earth $L_2$ DE are reachable from the Earth-Moon $L_2$ DE. It is also apparently more likely that the Sun-Earth $L_1$ DE will be reachable before the Sun-Earth $L_2$ DE. 
	
	\subsection{Areal Density vs. Cone Limit Trade-off}\label{section:res2}
	
	One of the key use cases for constructing these isochrones is to make a principled comparison between propulsion performance profiles under otherwise comparable conditions. For solar sails, a primary tradeoff is between the sail's areal density (driving the characteristic acceleration $a_c$) and the maximum admissible cone angle $\alpha_\text{max}$. These quantities are usually at odds because lower areal densities are associated with larger deployed sail areas that can result in higher disturbance torques; the capacity to mitigate these disturbances generally drive higher areal densities (reduced reflective area for reflectivity-control devices, increased reaction wheel mass, etc.).
	
	The 30-day $L_1$ DE isochrones for the three solar sail point designs are overlaid in Fig. \ref{fig:sail-comparison} below. All three are capable of transiting out the $L_2$ gateway in this time horizon. The enclosed areas of their projections are about $75,500~\text{Mm}^2$ (Solar Cruiser), $56,400~\text{Mm}^2$ (NEA Scout), and $35,000~\text{Mm}^2$ (Vanguard), respectively. Remarkably, Solar Cruiser's more than twofold advantage in areal density translates to less than a $34\%$ increase in reachable planar position by virtue of limited attitude control authority. A separate study shown in Fig. \ref{fig:amax-comparison} examines the effect of a higher admissible cone angle for the Solar Cruiser design, were the cone limit $\alpha_\text{max}$ to be relaxed from $17\degree$ to $30\degree$; this shows an increase in planar reachability of over 70\% to $128,600~\text{Mm}^2$. 
	
	
\begin{figure*}[tbp]
    \centering
    \includegraphics[width=0.95\textwidth]{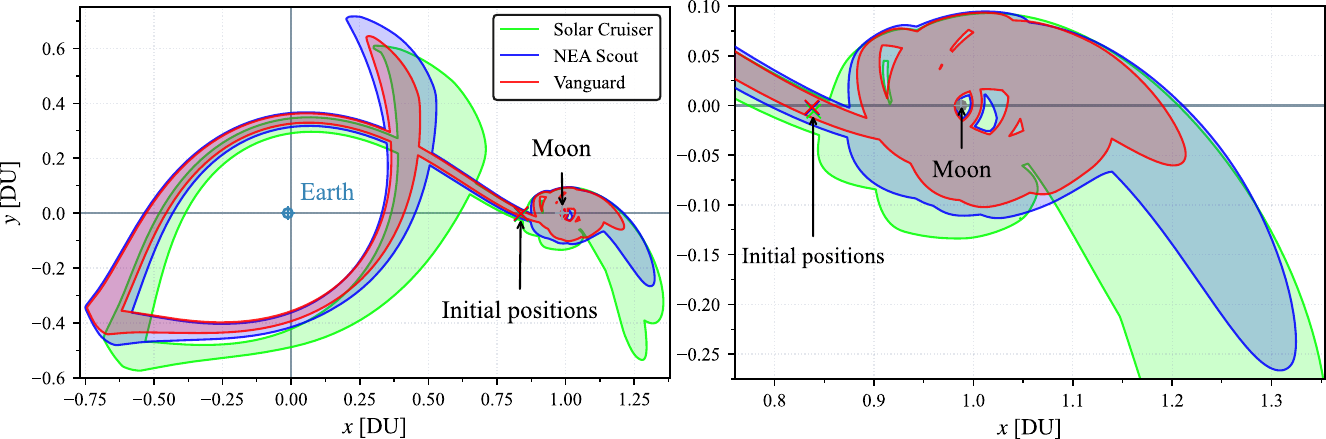}
    \caption{Comparison of Solar Cruiser, NEA Scout, and Vanguard ($a_c\in\{0.12, 0.05, 0.03\}~\text{mm/s}^2$, $\alpha_\text{max}\in\{17\degree, 45\degree, 60\degree\}$) at the 30-day time horizon.} 
    \label{fig:sail-comparison}
\end{figure*}	

\begin{figure*}[tbp]
    \centering
    \includegraphics[width=0.85\textwidth]{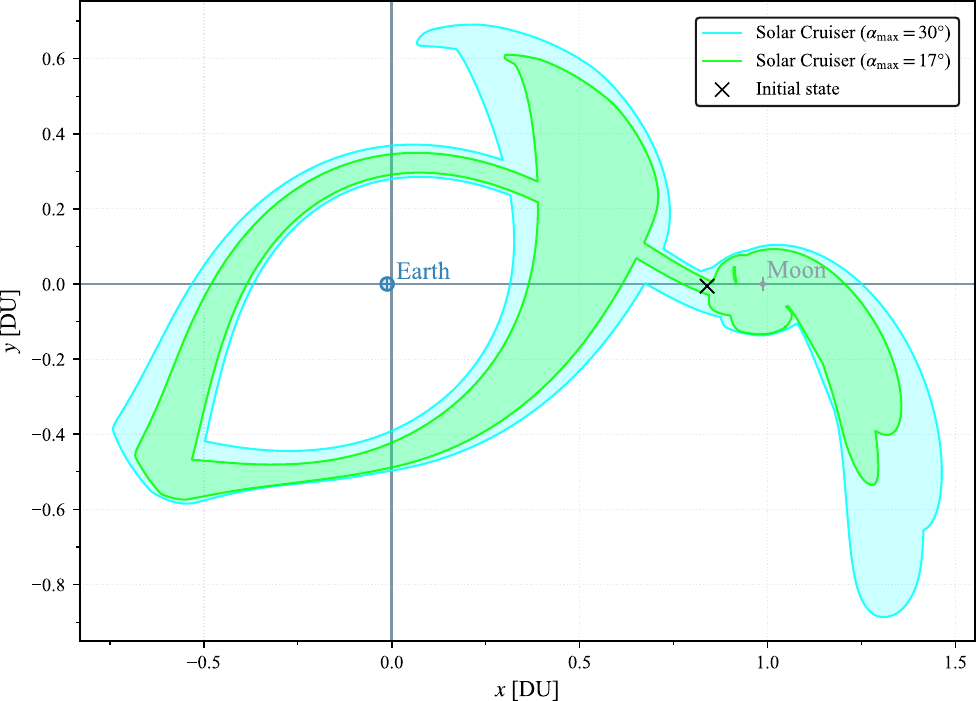}
    \caption{Comparison of cone limits for Solar Cruiser at the 30-day time horizon.}
    \label{fig:amax-comparison}
\end{figure*}	

	Even the highest-areal-density solar sail (Vanguard) is capable of both bounded motion relative to the $L_1$ DE initial position and transfer to the $L_2$ DE in the 30-day time horizon. In Fig. \ref{fig:vgL1_30d} below, representative trajectories for each of these motion types is visualized along with the sail's control history for each transfer. 
	
\begin{figure*}[tbp]
    \centering
    \includegraphics[width=\textwidth]{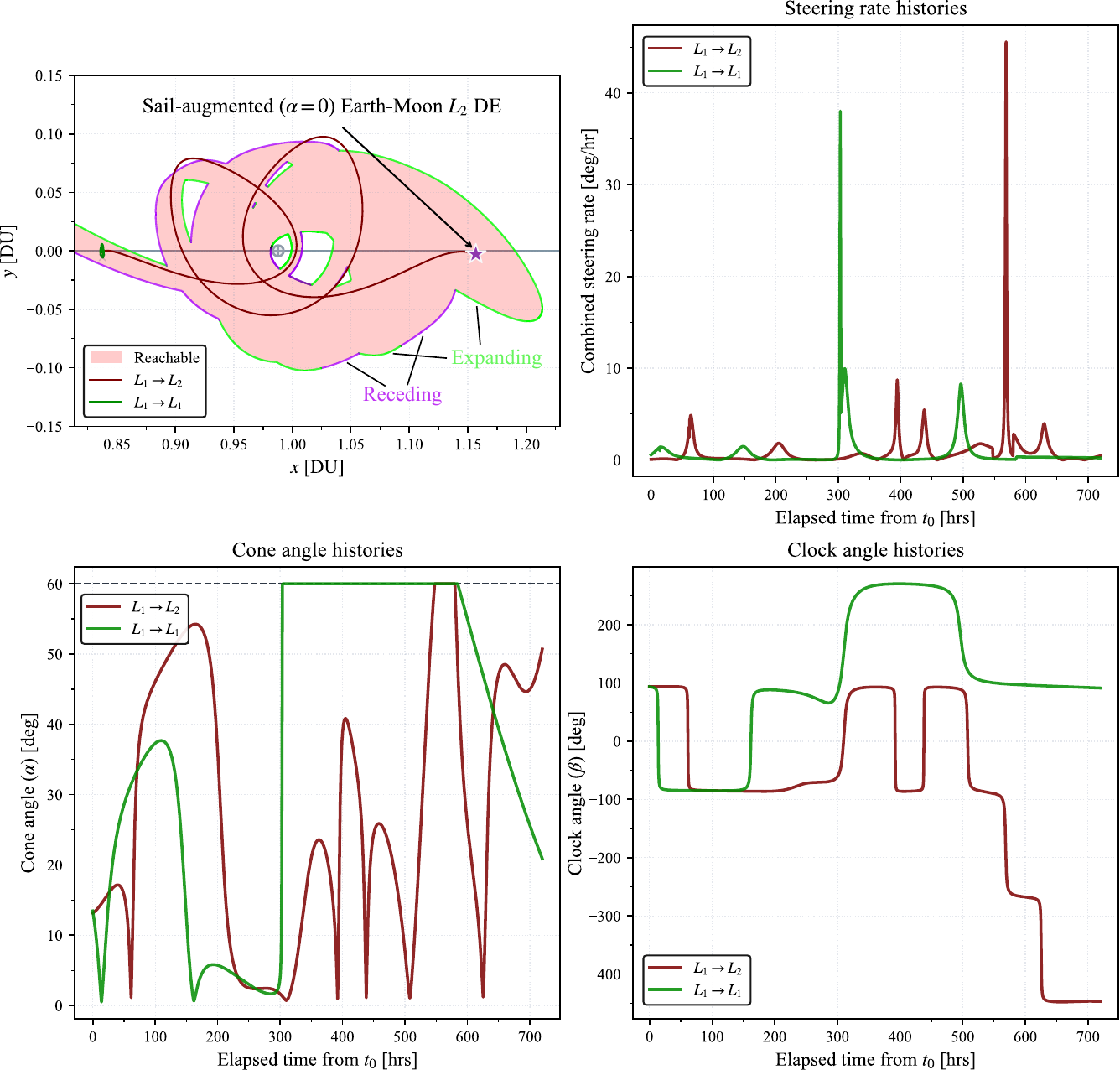}
    \caption{Visualization of two Vanguard trajectories reachable within 30 days and associated control angle profiles. The boundary coloring corresponds to locally expanding (green) and receding (magenta) wavefront segments.}
    \label{fig:vgL1_30d}
\end{figure*}	

The $L_1$ bounded trajectory resembles a planar Lyapunov with variable amplitude, while the $L_2$ transfer uses a two-revolution pump. This figure's top-left panel also colors the reachable set boundary according to the sign of the local wavefront velocity, as discussed in \cite{funkeReachableSetBoundary2026a}, where expanding (green) wavefront satisfies $-\mathbf{p}_f^\top \mathbf{f}_f > 0$ and vice-versa for receding wavefront (magenta). This \emph{post-hoc} classification is a cheaper and preferable alternative to navigating topologically-disjoint isochrones with the affine chart imposing a fixed cost function via the transversality condition. 

\begin{figure*}[tbp]
    \centering
    \includegraphics[width=0.8\textwidth]{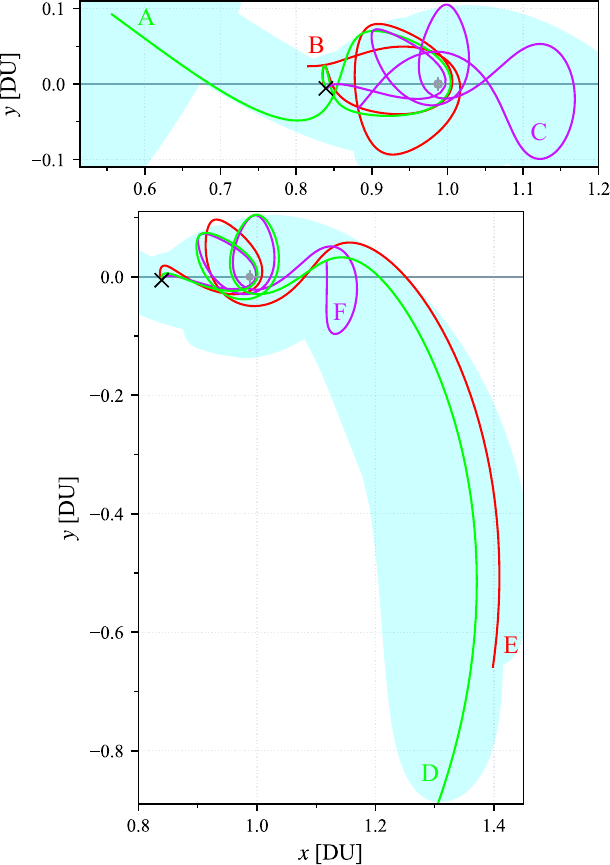}
    \caption{Non-exhaustive comparison of trajectory motion archetypes for the ideal Solar Cruiser with $\alpha_\text{max} =30\degree$.}
    \label{fig:motion-types}
\end{figure*}

Along the lines of the discussion in subsection \ref{section:res1}, a variety of different motion archetypes can be identified from the isochrone wavefront geometry; Fig. \ref{fig:motion-types} examines six trajectories from the relaxed-cone-limit Solar Cruiser point design, labeled A-F. All trajectories except D terminate on a self-intersecting region of the isochrone fiber; only D lies on the reachable set boundary. 

\begin{itemize}
\item A: Awaits proper phasing to execute a single-revolution return through the $L_1$ gateway. 
\item B: Immediate departure toward the moon with a double-revolution return through the $L_1$ gateway. 
\item C: Immediate departure with a double-revolution transfer to the $L_2$ vicinity and a near-return to the $L_1$ vicinity. 
\item D: Immediate departure toward the moon with a double-revolution escape through the $L_2$ gateway.
\item E: Awaits proper phasing to execute a single-revolution escape through the $L_2$ gateway. 
\item F: Immediate departure with a double-revolution transfer to the $L_2$ vicinity, establishes a Lyapunov-type trajectory. 
\end{itemize}

	While tracing isochrone boundaries through the tangled self-intersections in the Moon region adds little to the reachable set boundary, it grants insight into distinct motion archetypes that are otherwise obscured by a distilled representation of the reachable set. Mission planners might use this to identify characteristics of attainable motion that satisfy operational objectives and restrict their analysis to branches that preserve these characteristics. 
	
	\subsection{Effect of Non-Ideal Reflection}\label{section:res3}
	
\begin{figure}[tbp]
    \centering
    \includegraphics[width=\columnwidth]{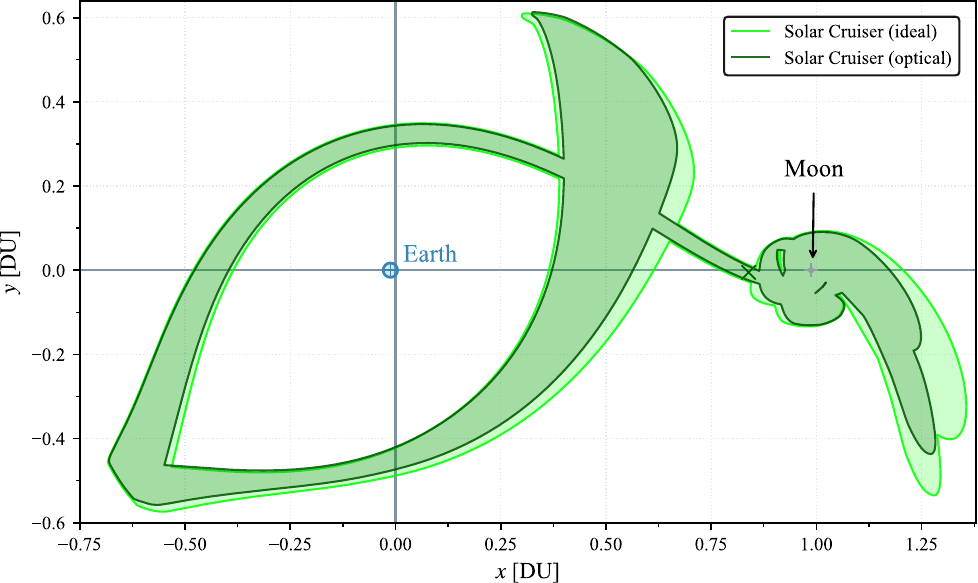}
    \caption{Comparison of 30-day isochrones for ideal and optical Solar Cruiser reflection models.}
    \label{fig:ideal-v-optical}
\end{figure}

	In a similar vein to comparing solar sail performance characteristics, isochrones can also be used to compare the kinematic outcomes of modeling physics with differing fidelity. For example, Fig. \ref{fig:ideal-v-optical} compares the ideal-reflection model of Solar Cruiser ($\psi_o=0.5, \nu_o=0.0$) with the thermo-optical model including diffuse and specular reflection, absorption, and infrared radiation ($\psi_o=0.426465, \nu_0=-0.014677$) with first-order steering solution, as used in \cite{oguriSolarSailingPrimer2022}. These show that the assumption of ideal reflection results in a projected reachable-area overestimate of about $16,000~\text{Mm}^2$ or $27\%$ over the optical model in this scenario. 

	\subsection{Comparison with Electric Propulsion}\label{section:res4}
	
\begin{figure}[tbp]
    \centering
    \includegraphics[width=\columnwidth]{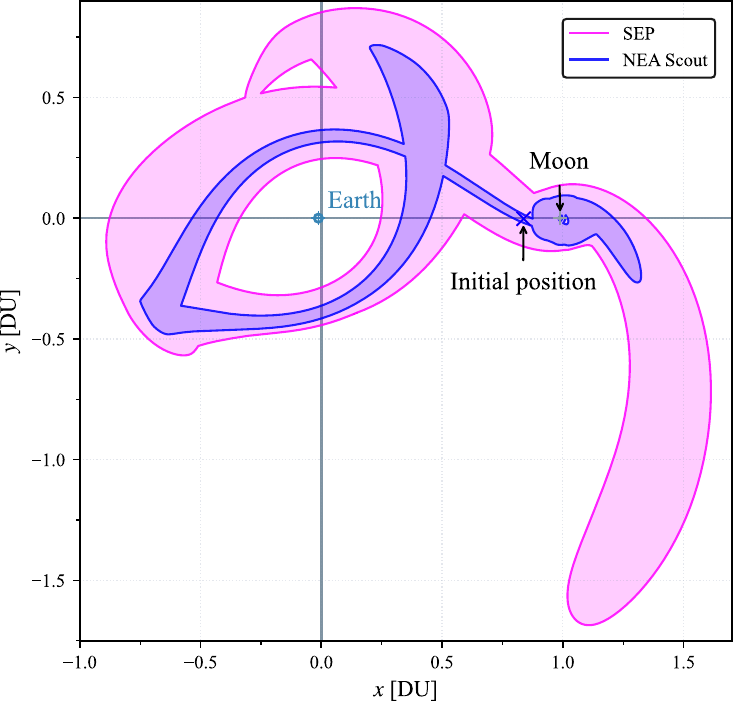}
    \caption{Comparison of 30-day isochrones for the NEA Scout solar sail and a solar-electric propulsion spacecraft with similar peak acceleration.}
    \label{fig:sep_sail_comparison}
\end{figure}

	Beyond comparing differences between point designs of the same phenomenologies, this reachable set method can be used to characterize trade-offs between fundamentally different propulsion types. Fig. \ref{fig:sep_sail_comparison} below compares the NEA Scout solar sail point design to its solar-electric propulsion counterpart with $m_0 = 660.91~\text{kg}$, $I_{sp}=1500~\text{s}$, and $T_\text{max}=39~\text{mN}$. Both spacecraft have comparable peak admissible acceleration; the sail can achieve $0.05~\text{mm/s}^2$ with $\alpha=0$, while the SEP spacecraft's thrust increases from $0.0590$ ($18\%$ higher) to $0.0596~\text{mm/s}^2$ due to a constant rate of mass ejection. The key driver of the difference is the decoupling of the SEP spacecraft's thrust magnitude and orientation, resulting in a larger admissible control set. 
	
	In direct comparison, the solar sail can only reach $21\%$ of the $\approx269,000~\text{Mm}^2$ projected planar reachability of the SEP spacecraft, although it could functionally accomplish similar outcomes (both spacecraft have their choice of Earth-bound, $L_1$-bound, Moon-bound, Moon-impacting, $L_2$-bound, or $L_2$-transiting trajectories). The SEP spacecraft would have used up $153.75~\text{m/s}$ (or $3.24\%$) of its onboard $\Delta v$ capacity, whereas the sail's expenditure of 30 days out of a notional 5-year mission life places its mission life ablation at $1.64\%$.
	
	
		\subsubsection{Verification of the SEP Isochrone}

	Tracing the boundary of the SEP isochrone was more computationally intensive than for any of the solar sail spacecraft. The first reason for this is that the higher control authority generated more bifurcations in the isochrone, resulting in an additional 4 disjoint loops. The second reason, also driven by control authority, was that the hard-deck constraint was activated for a larger proportion of the continuation manifold; the SEP spacecraft can easily reach every longitude on the lunar surface by 25 days. 
	
	Fig. \ref{fig:sepL1_verify} below shows the verification process described in subsection \ref{section:verification} applied to the union of disjoint SEP isochrones. Whereas random sampling of the adjoint method can produce a large number ($>10,000$) of samples cheaply, these samples tend to cluster around certain regions (a specific arc in the Earth region, a tangle around the Moon, and a lobe in the exterior region). A 5-iteration IMF run of 360 points revealed more coverage of the leading Earth-ward wavefront. Jacobian-colored sampling of initial costates was capable of much more uniform coverage of the reachable set, although it was predicated on seeding from the obtained isochrone boundary points and required re-seeding in many locations. 

\begin{figure*}[tbp]
    \centering
    \includegraphics[width=\textwidth]{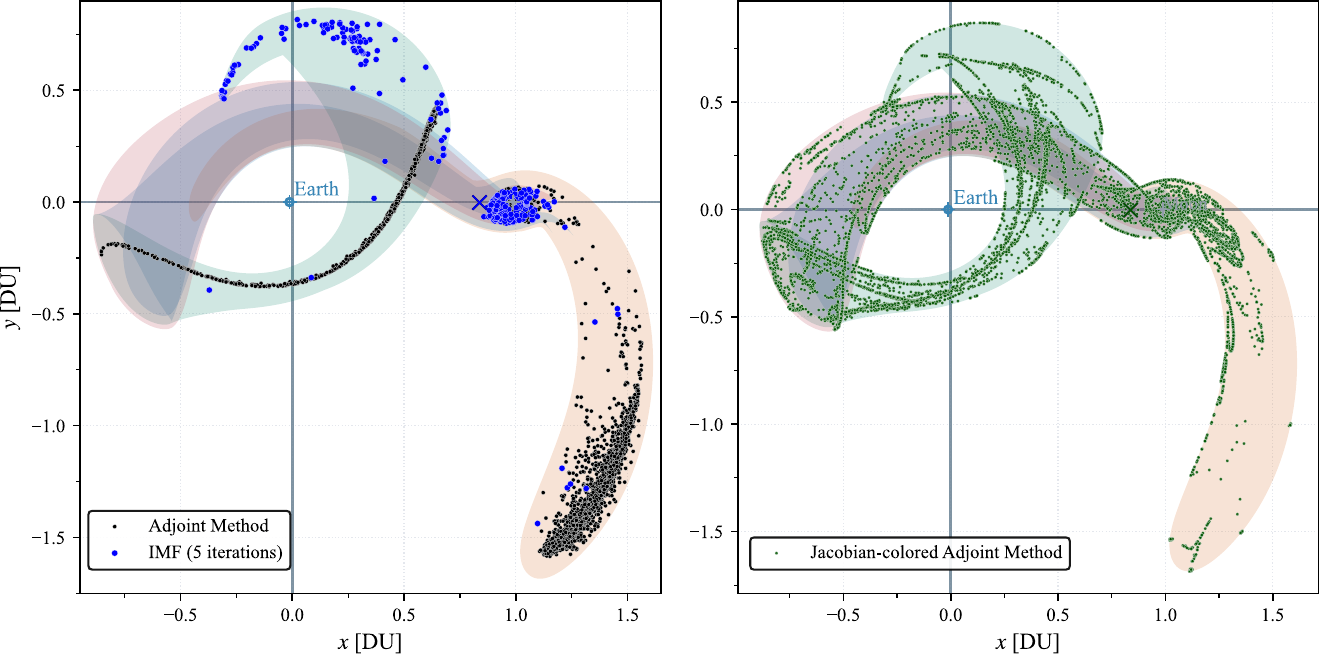}
    \caption{Verification of the 30-day SEP isochrone. (Left) 10,233 IVP endpoints flowed from $\mathbf{p}_0$ drawn from a random Sobol'-Marsaglia distribution on $S^5$. (Right) 8496 IVP endpoints drawn from various Jacobian-colored $\mathbf{p}_0$ distributions. }
    \label{fig:sepL1_verify}
\end{figure*}

	\subsection{Limitations \& Future Work}
	
	This reachable-set analysis of solar sail capability has relied on a simplified solar sail force model that does not take into account non-planar sail geometry or 6-degree-of-freedom constraints (i.e., full translational coupling with attitude dynamics), although this could be approached by promoting the control angles $\alpha, \beta$ to state variables and introducing reaction wheel torques as the control variables, allowing attitude control constraints to be included in the problem construction; these could be obtained in a homotopy of attitude control authority starting from these simpler isochrones. 
	
	Some dynamics are not modeled, such as eclipses and non-spherical Moon gravity, both of which would have some impact on the resulting isochrones; however, early testing suggested that cylindrical eclipses have only a slight impact on isochrone morphology, a modeling assumption that was dwarfed by others such as assuming ideal sail reflection. Gravitation from other planets could be easily added to this paper's formulation of the $N$-body problem dynamics, although these effects are far exceeded by the gravitation from the Earth, Moon, and Sun. 
	
	Some constraints are not modeled, such as slew rate limits for the solar sails. In reality, each sail would have slew rates limited by their attitude control authority, with higher limits in the pitch and yaw axes than the roll axis (sail-plane). Actual operational limits for NEA Scout and Solar Cruiser can be found in the literature: NEA Scout's limits were (144, 72) deg/hr \cite{pezentEarthAsteroidNEA2018} while Solar Cruiser's limits were (36, 12.6) deg/hr \cite{shenSolarCruiserDisturbance2026} for pitch/yaw and roll axes, respectively. A more operationally-realistic approach would not only constrain these slew rates, but implement guidance as a series of discrete turn-and-hold attitude commands in lieu of continuous reference-tracking. This next level of guidance fidelity would require a more sophisticated reformulation of the optimal control problem, perhaps building upon the literature for sampled-data control optimization \cite{trelatOptimalSampleddataControl2016}. The results reported are thus an optimistic superset of the operationally-constrained reachable sets. 
	
	The verification method involving batched IVP flows from random or sensitivity-colored distributions of $\mathbf{p}_0$ is highly parallel and convenient for revealing incompleteness in the search for disjoint isochrone loops, but it cannot certify that all disjoint loops have been found. The analyst would need to determine their own sense of a correspondence between sample size and a desired level of confidence in the completeness of the representation. 
	
	Future work may involve an adaptation of this continuation routine to a held-attitude solar sail control parameterization (e.g. 4, 6, or 12-hour attitude holds in the $\mathcal{S}$ frame), a more realistic operating mode than a continuous attitude control profile. Also, fuel-constrained isochrones following a similar implementation to \cite{funkeReachableSetBoundary2026a} can be generated and compared to these held-attitude solar sails, representing more realistic operational comparisons. These reachable-set methods could also be extended to enable the identification of minimum-time transfers between bounded trajectories in the Earth-Moon and Sun-Earth dynamical regimes. 
	
\section{Conclusion}

\begin{table*}[t!]
  \centering
  \footnotesize
  \caption{Attribution of LLM/agent involvement in the research process}
   \label{tab:LLM}
  \vspace{0.6em}
  \begin{tabular}{l c c c}
\hline
    \textbf{Component} & \textbf{Model(s) Used} & \textbf{Nature of Contribution} &  \textbf{Scope}   \\
\hline
    Research Planning  & None  & Human involvement only  & 0\%   \\
    Literature Review  & None  & Initial literature survey: Human involvement only  & 0\%   \\
    Literature Review & None  & Gap Identification: Human involvement only  & 0\% \\
    Literature Review  & Neon  & Deeper research into existing literature  & 100\%   \\
    Theory Synthesis   & Argon & Conceptual verification: HJB theory compatibility                  & 80\%    \\
    Theory Validation & Astra, Opus  & General error-checking & 100\%    \\
    Methodology &  Opus & Suggested Sobol' improvement to Marsaglia IVP sampling & 100\%    \\
    Methodology &  Flash & Suggested Clenshaw recurrence for ephemeris retrieval & 100\%    \\
    Methodology &  Flash & Identified covariant transformation for PMP costates & 100\%    \\
    Methodology &  Argon & Suggested Jacobian coloring for directed IVP sampling& 100\%    \\
    Methodology &  Opus & Suggested sensitivity-informed directed push for IVP samples & 100\%    \\
    Methodology &  Opus & Formulated deck-touch charts; we suggested projective form& 90\%    \\
    Methodology &  Opus & Formulated collocation rescue at our suggestion& 90\%    \\
    Methodology & Astra & Distillation via non-zero winding of enclosed areas & 80\% \\
    Methodology & Flash & Partial code generation for force model \& transformations & 60\% \\
    Methodology & Flash & Suggested sun-aligned ecliptic pole coordinate system & 100\% \\
    Methodology & Flash & Code generation and log parsing for benchmarks & 100\% \\
    Results & Argon & Provided planning input on experiment matrix & 50\% \\
    Results & Sonnet, Opus & Code generation and testing for autonomous PALC routine & 100\% \\
    Results & Sol, Astra & Code generation for interactive results viewer & 100\% \\
    Manuscript & None & Planned, structured, and written by the authors & 0\% \\
    Manuscript & Opus & General error-checking and review & 40\% \\
    Manuscript & Neon, Flash & LaTeX typesetting assistance & 50\% \\
\hline
  \end{tabular}
\end{table*}

	Solar sails offer a propellantless alternative to conventional fuel-laden missions at the cost of control authority; nevertheless, their potential for accumulated orbit change over long time horizons is significant. The chaotic multi-body gravity environment also admits wide-ranging transport over long enough time horizons. Reachable sets offer a suitable tool for the analysis of solar sail transport in multi-body regimes, so long as the method used to construct them can represent non-convexities and self-intersections, tolerate time horizons commensurate with the synodic period, and withstand the severe dynamical distortion inherent to this problem. Given these requirements, a pseudo-arclength continuation approach is adopted in which families of initial PMP costates flowing to 1D geometric fold points on the 3D position reachable set are traced.  
	
	Rapid prototyping, exhaustive testing, edge-case handling, and extensive tooling of the continuation algorithm were made feasible with the use of artificial intelligence coding agents. Autonomous generation and verification of 30-day position isochrones can occur in fewer than 8 GPU-hours, opening up possibilities of principled phenomenology comparisons for mission design on decision-relevant timelines. This article presents a few examples of the insights that can be gained from this analysis, such as the persistence of $L_1$- and $L_2$-bounded solar sail trajectories across capability strata, the characteristics of optimal transport between the $L_1$ and $L_2$ gateways, and the relative significance of steeper admissible cone angles revealing only a 34\% difference in planar reachability between a 40-meter flagship sail and a 10-meter CubeSat sailcraft.

\section*{Funding Sources}

The authors wish to acknowledge the financial support of the U.S. Space Force through its University Partnership Program, which pays the salary, tuition, and fees of the corresponding author. This work has been approved for public release; distribution is unlimited (Public Affairs case number 2026-0854). 

\section*{Disclaimer}
The views expressed in this article are those of the authors and do not reflect the official policy or position of the Department of the Air Force, Department of Defense, or the U.S. Government. 

\section*{Acknowledgments}
The authors wish to thank Dan Scheeres, Robyn Natherson, Conor Benson, Casey Heidrich, Dammenick Henry, and Jay McMahon for their stimulating conversations related to the work in this paper. This work would not have been possible without their questions and feedback in developing these concepts from their earliest stages. 

The authors acknowledge the use of large language models (LLMs) in the research process. The scope of this use includes the identification of relevant literature from across scientific disciplines, the synthesis and verification of theory and terminology, contributions to the methodology, and the development of software to rapidly generate and curate results with visualization support (model-assisted engineering). The authors used the following LLMs and coding agents at various phases of the project: Gemini 3.8 Flash, Gemini 4 Neon, Gemini 4 Argon, GPT 6.1 Sol, GPT 6 Astra, Claude Sonnet 5.5, and Claude Opus 5.5. The authors accept full responsibility for the verification and accuracy of the integrated research product. Table \ref{tab:LLM} details the provenance of this paper's contributions and supporting methods. 


\section*{CRediT authorship contribution statement}
\textbf{Zachary K. Funke:} Conceptualization, Methodology,  Investigation,  Formal analysis, Software, Validation, Visualization, Writing -- original draft. \textbf{Marcus J. Holzinger:} Conceptualization, Resources, Supervision, Writing -- review \& editing.

\section*{Declaration of competing interest}
The authors declare that they have no known competing financial interests or personal relationships that could have appeared to influence the work reported in this paper.

\section*{Data availability}
Datasets can be made available on request pending additional determination for public release. Public Affairs case number 2026-0854 covers this manuscript only. 

\FloatBarrier
\bibliographystyle{elsarticle-num}
\bibliography{Acta-sailReachability}

\end{document}